\documentclass[11pt]{article}

\usepackage{amsmath,amssymb,amsthm,mathtools}
\usepackage{tikz}
\usepackage{mathrsfs}
\usepackage{bm}
\usepackage{xcolor}
\usepackage[margin=1in]{geometry}
\usepackage{enumitem}
\usepackage[hidelinks]{hyperref}
\usepackage[capitalize]{cleveref}
\usepackage{lineno}
\usepackage[all,cmtip]{xy}

\theoremstyle{definition}
\newtheorem{theorem}{Theorem}[section]
\newtheorem{proposition}[theorem]{Proposition}
\newtheorem{lemma}[theorem]{Lemma}
\newtheorem{corollary}[theorem]{Corollary}
\newtheorem{definition}[theorem]{Definition}
\newtheorem{example}[theorem]{Example}
\newtheorem{remark}[theorem]{Remark}
\newtheorem{problem}[theorem]{Problem}

\newcommand{\setcreftype}[1]{%
  \AddToHook{env/#1/begin}{\crefalias{theorem}{#1}}}

\setcreftype{proposition}
\setcreftype{lemma}
\setcreftype{corollary}
\setcreftype{definition}
\setcreftype{example}
\setcreftype{remark}
\setcreftype{problem}

\DeclareMathOperator{\Aut}{Aut}
\DeclareMathOperator{\End}{End}
\DeclareMathOperator{\Hom}{Hom}
\DeclareMathOperator{\FPdim}{FPdim}
\DeclareMathOperator{\Rep}{Rep}
\let\Vec\relax
\DeclareMathOperator{\Vec}{Vec}
\DeclareMathOperator{\Irr}{Irr}
\DeclareMathOperator{\Stab}{Stab}
\DeclareMathOperator{\Gal}{Gal}
\DeclareMathOperator{\tr}{tr}

\newcommand{\C}{\mathcal C}
\newcommand{\D}{\mathcal D}
\newcommand{\E}{\mathcal E}
\newcommand{\F}{\mathcal F}
\newcommand{\M}{\mathcal M}
\newcommand{\K}{\mathcal K}
\newcommand{\one}{\mathbf1}
\newcommand{\CC}{\mathbb C}
\newcommand{\id}{\mathrm{id}}
\newcommand{\alg}{\mathrm{alg}}
\newcommand{\br}{\mathrm{br}}
\newcommand{\onto}{\twoheadrightarrow}
\newcommand{\into}{\hookrightarrow}
\newcommand{\opp}{\mathrm{op}}

\newcommand{\etal}{\'etale}
\newcommand{\cent}{\mathcal Z_2}
\newcommand{\cl}{\mathrm{cl}}
\newcommand{\rad}{\mathrm{Rad}}
\newcommand{\res}{\operatorname{Res}}
\newcommand{\Et}{\operatorname{Et}}
\newcommand{\Ind}{\operatorname{Ind}}
\newcommand{\can}{\operatorname{can}}
\newcommand{\Core}{\operatorname{Core}}
\newcommand{\Tan}{\operatorname{Tan}}

\hypersetup{pdftitle={Galois Extensions of \'Etale  Algebras in Braided Fusion Categories},pdfauthor={J. Greenough},pdfkeywords={Galois realization, braided fusion category, modular category, Tannakian subcategory, etale algebra, Hopf link, de-equivariantization}}
\title{Galois Extensions of \'Etale  Algebras in Braided Fusion Categories}
\author{Justin Greenough}
\date{\today}
\begin{document}
\maketitle

\begin{abstract}
We study finite-group realization by Galois extensions of connected \etal\ algebras in braided fusion categories. A finite group $G$ is realizable over a prescribed base $B$ if and only if $\Rep(G)$ embeds as a full Tannakian subcategory of $\C_B^0$. We give a numerical criterion for recognizing such extensions using Frobenius--Perron dimensions, without assuming pseudo-unitarity. For two successive Galois extensions, we compute the defect of the
composite from the intersections of an associated Tannakian subcategory with its translates. The composite admits a Galois closure if and only if these translates pairwise centralize one
another. We also characterize when two Galois algebras over the same base admit a common Galois enlargement and identify the group of the least such enlargement as a fiber product. Applications include Hopf-link tests in unitary modular categories, a classification of Galois algebras in $SU(2)_k$, and descriptions of local categories over coset algebras in twisted finite-group doubles. 
\end{abstract}
\medskip
\tableofcontents

\section{Introduction}
Although almost everything below holds over more general fields, fix a braided fusion category $\C$ over $\CC$ and a connected \etal\ algebra $B\in\C$. It is interesting to ask which finite groups can be realized as
\[
\Aut_{\alg,\C}(A\mid B) =\{g\in\Aut_{\alg,\C}(A):g|_B=\id_B\},
\]
the group of algebra isomorphisms of a connected \etal\ algebra $A$ in $\C$ for some Galois extensions $B\into A$ in the sense of \cref{def:galois}, and to examine how these realizations behave under successive extensions and common enlargement. It is useful to consider the braided fusion category
\[
\D=\C_B^0,
\]
of \emph{local} right $B$-modules in $\C$. This is a full subcategory of the category of right $B$-modules, $\C_B$, with tensor product $\otimes_B$ and unit $B$. A Galois extension is then the regular algebra of a full Tannakian subcategory of $\D$. 
\cref{thm:recognition} extends the pseudo-unitary maximally symmetric algebra criterion of Bischoff--Davydov \cite[Section~4]{BD20} to arbitrary braided fusion categories. Applied in
$\C_B^0$, this criterion implies that $A/B$ is Galois if and only if
\begin{equation}\label{eq:intro-recognition}
\dim_{\CC}\End_B(A) =\frac{\FPdim_{\C}(A)}{\FPdim_{\C}(B)}
\end{equation}
without any assumed spherical structure. Galois extensions satisfy a subgroup correspondence (\cref{prop:correspondence}), and in the pseudo-unitary setting they also admit a fixed-object characterization (\cref{prop:fixed-recognition}).

One question concerns compatibility of realizations. Two successive Galois extensions can have a composite that is not Galois, and likewise two Galois algebras over the same base need not admit a common Galois enlargement. 
To be more precise, take a braided fusion category $\D$ and consider successive Galois extensions $\one\into A\into C$. In applications over $B$, take $\D=\C_B^0$. Put
\[
Q=\Aut_{\alg,\D}(A),\qquad N=\Aut_{\alg,\D}(C\mid A),\qquad \M=\D_A = A-\textrm{Mod}.
\]
The $A$-algebra $C$ determines a Tannakian subcategory $\F\simeq\Rep(N)$ of the neutral local category $\M_e=\D_A^0$, on which $Q$ acts by braided tensor autoequivalences $T_q$. Our principal observations are as follows.
\begin{enumerate}
\item Every algebra automorphism of $C$ in $\D$ preserves $A$, and
restriction gives an exact sequence of finite groups
\begin{equation}\label{eq:intro-stabilizer}
1\longrightarrow N\longrightarrow\Aut_{\alg,\D}(C) \longrightarrow\Stab_Q(\F)\longrightarrow1.
\end{equation}
The composite is Galois if and only if $\F$ is $Q$-stable (\cref{thm:restriction}). \cref{prop:splitting} describes splitting of this sequence through equivariant algebra structures and, for abelian $N$, an explicit group-cohomology class.

\item The intersection formula (\cref{thm:defect}) gives
\begin{equation}\label{eq:intro-defect}
\Delta_{\D}(C)
= \FPdim_{\D}(C)-\dim_{\CC}\End_{\D}(C)
= \sum_{q\in Q}
  \bigl(|N|-\FPdim(\F\cap T_q\F)\bigr)
\end{equation}
which vanishes if and only if $T_q\F=\F$ for every $q\in Q$.

\item A connected \etal\ algebra $R$ admits a Galois closure if and only if $\langle R\rangle$ is Tannakian, equivalently if and only if $c_{R,R}^2=\id_{R\otimes R}$ (\cref{thm:closure}). This can also be detected from the free $R$-module $R\otimes R$. Let $W_R$ be the sum of its nonunit isotypic components. Then $W_R$ is local if and only if $R$ admits a Galois closure. When the closure exists, $W_R$ generates a Tannakian category equivalent to the representation category of the group of algebra automorphisms of $R^{\cl}$ fixing $R$ pointwise (\cref{thm:defect-module-closure}). For the composite $C$, a closure exists if and only if the translates $T_q\F$ centralize one another. The Galois group of $C^{\cl}$ is an extension of $Q$ whose kernel is a subdirect product of copies of $N$ (\cref{thm:orbit-closure}).

\item Two prescribed Galois algebras admit a common Galois enlargement if and only if their Tannakian subcategories centralize one another. Under compatible identifications, the least common enlargement has group $G_1\times_PG_2$, where $\Rep(P)$ is the intersection of the two subcategories. The degree of the least common enlargement is $|G_1||G_2|/|P|$ (\cref{thm:compositum}).
\end{enumerate}

Using the local-module language of \cref{sec:local-structure} we describe change-of-base, relative dimensions, and the effect of base automorphisms. A Tannakian subcategory centralizing the base has a full fusion image determined by the largest subobject of $B$ belonging to that subcategory (\cref{prop:tannakian-base-change}). Over the course of this note we describe local categories over intermediate algebras by subgroup restriction of crossed categories, bound the lengths of Galois towers, and relate maximal realizations to the categorical core and Tannakian radical.

In \Cref{sec:modular-applications} we look at a few concrete applications. In a unitary modular category, the Hopf-link evaluation is
\[
\mathsf H(X,Y)=\tr(c_{Y,X}c_{X,Y}).
\]
A connected \etal\ algebra $R$ admits a Galois closure exactly when $\mathsf H(R,R)=d(R)^2$, and Galois algebras $A_i$ admit a common enlargement exactly when $\mathsf H(A_i,A_j)=d(A_i)d(A_j)$ for every $i<j$ (\cref{cor:hopf-realization}). We describe realizations in pointed categories and classify Galois algebras in $SU(2)_k$ for $k\ge1$, and show that e.g. the only nontrivial Galois algebra there is of the form $V_0\oplus V_k$, and occurs if and only if $4\mid k$ (\cref{prop:su-two}). For $H\le G$, \cref{cor:subgroup-double} identifies the local category over the coset algebra by
\[
\bigl(\mathcal Z(\Vec_G^\omega)\bigr)^0_{\CC^{G/H}} \simeq\mathcal Z(\Vec_H^{\omega|_H}).
\]
The towers associated to \(C_4\) and \(C_2\times C_2\) have restriction sequences with different extension classes, and the associated modular categories give different values of the Reshetikhin--Turaev invariant of $\mathbb{RP}^3$ (\cref{rem:gauge-lifting}).

Our recognition criterion builds on the work of Bischoff--Davydov on maximally symmetric \etal\ algebras \cite[Section~4]{BD20} and on the characterization of normal tensor functors by Brugui\`eres--Natale \cite[Propositions~6.7 and~6.9]{BN11}. The automorphism sequence for a stable algebra and its splitting criterion are due to Bischoff--Jones--Lu--Penneys \cite[Theorems~3.6 and~3.7]{BJLP19}. We apply this sequence to restriction in a Galois tower and use the translates of the upper Tannakian subcategory to compute the defect and determine whether the composite admits a Galois closure. We use the free-module and local-module constructions of \cite{EGNO15,DMNO13} and the crossed de-equivariantization, centralizers, and categorical core of \cite{DGNO10}, the Tannakian radical of \cite{GN25}, the quantum-group algebra calculations of \cite{KO02}, and the finite-gauge and state-sum identifications of \cite{FQ93,TV13}. The focus here is the relative restriction, intersection, and closure descriptions within a prescribed realization diagram. The final section poses compatibility questions for these constructions and the higher gauge obstructions of \cite{CGPW16}.

\section*{Acknowledgements} The author thanks Dmitri Nikshych for his helpful comments on an earlier draft and for suggesting the papers of Brugui\`eres and Natale \cite{BN11} and of Bischoff, Jones, Lu, and Penneys \cite{BJLP19}. 

\section{Structure of the local module category}
\label{sec:local-structure}
In this section we introduce one of our main characters, the category $\C_B^0$, and develop results about changes of base. We examine centralizing Tannakian subcategories and automorphisms of the base object. The module-category and center constructions used below are standard. Many results developed in this section will be used throughout the paper, particularly those relevant to realization.

All categories are $\CC$-linear and all tensor functors are strong, linear, and exact. A fusion category is a finite semisimple rigid tensor category with simple unit. A fusion subcategory is full and closed under direct sums, direct summands, tensor products, and duals. Write $d_{\C}(X)=\FPdim_{\C}(X)$ for Frobenius--Perron dimension of an object $X$ of $\C$, and write $\FPdim(\C)$ for category dimension. Assume no pivotal or unitary structure unless stated. 

\subsection{Balanced tensor products and locality}
An algebra $B$ is \emph{\etal} if it is commutative and its multiplication $m_B:B\otimes B\rightarrow B$ splits as a bimodule morphism, and is \emph{connected} if $\Hom(\one,B)=\CC$. Fix a connected \etal\ algebra $(B,m_B,\eta_B)$ with unit map $\eta_B$ in a braided fusion category $\C$ with braiding $c$. In general we suppress associativity and unit constraints.

\begin{definition}\label{def:right-modules}
The category $\C_B$ of right $B$-modules in $\C$ has as objects pairs $(M,\mu_M)$, where $M\in\C$ and $\mu_M:M\otimes B\to M$ satisfies
\[
\mu_M(\mu_M\otimes\id_B)
=\mu_M(\id_M\otimes m_B),\qquad
\mu_M(\id_M\otimes\eta_B)=\id_M.
\]
A morphism $(M,\mu_M)\to(N,\mu_N)$ is a morphism $f:M\to N$ in $\C$ satisfying
\[
f\mu_M=\mu_N(f\otimes\id_B).
\]
\end{definition}
Thus
\[
\Hom_{\C_B}(M,N)=\Hom_B(M,N)
=\{f\in\Hom_{\C}(M,N):f\mu_M=\mu_N(f\otimes\id_B)\}.
\]
Identities and composition are inherited from $\C$. The forgetful functor $U_B:\C_B\to\C$ sends $(M,\mu_M)$ to $M$ and acts as the identity on underlying morphisms. Write $M$ for $(M,\mu_M)$ when the action is understood. Use the left action
\[
\lambda_M=\mu_Mc_{M,B}^{-1}:B\otimes M\longrightarrow M
\]
to make  $\C_B$ a monoidal category. Explicitly, the tensor product $\otimes_B$ is the coequalizer in $\C$
\begin{equation}\label{eq:balanced-product}
M\otimes B\otimes N
\;\substack{\xrightarrow{\ \mu_M\otimes\id_N\ }\\[-2pt]
\xrightarrow[\ \id_M\otimes\lambda_N\ ]{\hphantom{\mu_M\otimes\id_N}}}\;
M\otimes N\xrightarrow{q_{M,N}}M\otimes_BN.
\end{equation}
If $s:B\to B\otimes B$ is a bimodule section of $m_B$ and $e=s\eta_B$, then $M\otimes_BN$ is also the image of the idempotent endomorphism
\[
p_{M,N}=(\mu_M\otimes\lambda_N)
(\id_M\otimes e\otimes\id_N)\in\End_{\C}(M\otimes N).
\]
The bimodule identities for $s$ and the equation $m_Be=\eta_B$ give $p_{M,N}^2=p_{M,N}$. The coequalizer description shows that the resulting tensor product is independent, up to canonical isomorphism, of the chosen section.

\begin{definition}\label{def:local-module}
A right $B$-module is \emph{local} if
\begin{equation}\label{eq:locality}
\mu_Mc_{B,M}c_{M,B}=\mu_M.
\end{equation}
Equivalently, the two induced \emph{left} actions $\mu_Mc_{B,M}$ and $\mu_Mc_{M,B}^{-1}$ agree. Write $\C_B^0$ for the full subcategory of $\C_B$ consisting of local modules. 
\end{definition}

Pareigis calls such modules \emph{dyslectic} in \cite[Definition~2.1]{Par95}.

\begin{definition} A tensor functor $F:\C\to\mathcal A$ from a braided fusion category $\C$ to a fusion category $\mathcal A$ is called \emph{central} if there exist a braided tensor functor $\widetilde F:\C\to\mathcal Z(\mathcal A)$ and a monoidal natural isomorphism $U\circ\widetilde F\cong F$, where $U:\mathcal Z(\mathcal A)\to\mathcal A$ is the forgetful functor.
\end{definition}

\begin{proposition}\label{prop:local-tensor}
Let $(\C,c)$ be a braided fusion category over $\CC$, and let $(B,m_B,\eta_B)$ be a connected \etal\ algebra in $\C$. The category $\C_B$ is fusion with unit the regular module $(B,m_B)$, and $\D=\C_B^0$ is a fusion subcategory of $\C_B$. Moreover, $\D$ is braided, with braiding
\[
\overline c_{M,N}:M\otimes_B N\xrightarrow{\sim}N\otimes_B M,
\qquad M,N\in\D,
\]
uniquely determined by the commuting square
\begin{equation}\label{eq:descended-braiding}
\overline c_{M,N}q_{M,N}=q_{N,M}c_{M,N}.
\end{equation}
Furthermore, the free-module functor
\begin{equation}\label{eq:free-base}
F_B:\C\longrightarrow\C_B,\qquad
X\longmapsto(X\otimes B,\id_X\otimes m_B),
\end{equation}
is central and is left adjoint to the forgetful functor $U_B$. In particular,
\begin{equation}\label{eq:free-adjunction}
\Hom_B(X\otimes B,M)\cong\Hom_{\C}(X,U_BM).
\end{equation}
On morphisms, $F_B(f)=f\otimes\id_B$. 
\end{proposition}
\begin{proof}
The fusion structure on $\C_B$, the central structure on $F_B$, and the braided fusion structure on $\C_B^0$ are given in \cite[Sections~3.3--3.5]{DMNO13}. The induced braiding satisfies \eqref{eq:descended-braiding} by construction. The adjunction sends $f:F_B(X)\to M$ to $f\circ(\id_X\otimes\eta_B)$, with inverse $h\mapsto\mu_M\circ(h\otimes\id_B)$.
\end{proof}

The forgetful functor $U_B$ is exact and faithful though forgetting to $\C$ does not in general preserve tensor products by an isomorphism.

\subsection{Relative dimensions and change of base}

In the following suppress the forgetful functor $U_B$. 
\begin{proposition}\label{prop:local-dimensions}
For every $M,N\in\D=\C_B^0$,
\begin{equation}\label{eq:module-dimension}
d_{\D}(M)=\frac{d_{\C}(M)}{d_{\C}(B)}, \qquad d_{\C}(M\otimes_BN)
=\frac{d_{\C}(M)d_{\C}(N)}{d_{\C}(B)}.
\end{equation}
Additionally, $\FPdim(\C_B)=\frac{\FPdim(\C)}{d_{\C}(B)}$.
\end{proposition}

\begin{proof}
Apply \cite[Lemma~6.2.4]{EGNO15} to the dominant tensor functor $F_B$ with right adjoint $U_B$. For every $M\in\C_B$ this gives
\[
d_{\C}(U_BM)=r\,d_{\C_B}(M), \qquad r=\frac{\FPdim(\C)}{\FPdim(\C_B)}.
\]
Taking $M=B$, the tensor unit of $\C_B$, gives $r=d_{\C}(B)$. The inclusion $\D\hookrightarrow\C_B$ preserves Frobenius--Perron dimensions, and multiplicativity in $\D$ gives the formula for $M\otimes_B N$.
\end{proof}

Following \cite[Section~3.6]{DMNO13}, an \emph{algebra over $B$} is an algebra $A$ in $\C$ equipped with a unital algebra map $i:B\to A$ satisfying
\[
m_A\circ(i\otimes\id_A) = m_A\circ(\id_A\otimes i)\circ c_{A,B}^{-1}
\qquad\text{as maps } B\otimes A\to A.
\]
If $A$ is commutative, this identity follows from naturality of the braiding and commutativity of $m_A$. A morphism of algebras over $B$ from $(A,i)$ to $(A',i')$ is an algebra map $f:A\to A'$ such that $f\circ i=i'$.

\begin{proposition}\label{prop:local-transitivity}
Commutative algebras in $\D=\C_B^0$ correspond to commutative algebras over $B$ in $\C$, and connected \etal\ algebras correspond under this identification. For a connected \etal\ inclusion $B\into A$ there is a canonical braided equivalence
\begin{equation}\label{eq:local-transitivity}
(\C_B^0)_A^0\simeq\C_A^0
\end{equation}
identifying the underlying $A$-modules, their tensor products over $A$, and their braidings. For a chain $B\hookrightarrow A\hookrightarrow R$ of connected \etal\ algebras in $\C$, successive applications of this equivalence agree with the equivalence obtained directly from $B\hookrightarrow R$.
\end{proposition}

\begin{proof}
The correspondence for commutative algebras and its restriction to connected \etal\ algebras are given in \cite[Section~3.6 and Proposition~3.16]{DMNO13}. The braided equivalence \eqref{eq:local-transitivity} is \cite[Lemma~1.2]{DS16}. In our right-module convention this equivalence sends
an action $\rho:M\otimes_B A\to M$ to $\rho\circ q_{M,A}$. For a chain $B\into A\into R$, the quotient $M\otimes R\to M\otimes_A R$ factors through $M\otimes_B R$, so both constructions give the same $R$-action.
\end{proof}

For a connected \etal\ inclusion $B\into A$, we introduce
the relative-degree notation $d_B(A)$ using
\cref{prop:local-dimensions}. Viewing $A$ as an algebra
in $\C_B^0$ via \cref{prop:local-transitivity}, we have
\begin{equation}\label{eq:dimension-ratio}
d_{\C_B^0}(A)=d_B(A):=\frac{d_{\C}(A)}{d_{\C}(B)},
\qquad\End_{\C_B^0}(A)=\End_B(A).
\end{equation}
The algebra $\End_B(A)$ consists of right $B$-module endomorphisms without any kind of multiplicativity requirement. For a local $A$-module $M$ regarded as a local $B$-module by restriction along $B\hookrightarrow A$, the Frobenius--Perron dimensions satisfy
\[
d_{\C_B^0}(M)=d_B(A)\,d_{\C_A^0}(M).
\]
Both the ambient category and the degree normalization are compatible with extension in our sense.

\subsection{Centralizers and full faithfulness}
For a collection $\mathcal S$ of objects of $\C$, let $C_{\C}(\mathcal S)$ denote the centralizer of $\mathcal S$ in $\C$,  the full fusion subcategory of objects $X$ satisfying
\[
c_{S,X}c_{X,S}=\id_{X\otimes S} \qquad\text{for every }S\in\mathcal S.
\]
Centralizing $\mathcal S$ is equivalent to centralizing the fusion subcategory it generates, so
\[
C_{\C}(\mathcal S)=C_{\C}(\langle\mathcal S\rangle).
\]
For a single object $B$ write $C_{\C}(B)$ for $C_{\C}(\{B\})$, and put
\[
\K_B=C_{\C}(B).
\]

\begin{proposition}\label{prop:centralizing-free}
Recall $F_B$ from \cref{prop:local-tensor}.  For $X\in\C$, the free module $F_B(X)$ is local if and only if $X\in\K_B$. Hence $F_B$ induces a braided tensor functor
\[
F_B^0:\K_B\longrightarrow\D=\C_B^0, \qquad X\longmapsto X\otimes B,\quad f\longmapsto f\otimes\id_B.
\]
Let $\K\subset\K_B$ be a fusion subcategory, and let $B_{\K}$ be the largest subobject of $B$ belonging to $\K$. Then we have an isomorphism
\[
B_{\K}\cong\bigoplus_{X\in\Irr(\K)}\dim\Hom_{\C}(X,B)\cdot X
\]
i.e. $[X:B_\K] = \dim\Hom_{\C}(X,B)$ for any irreducible $X\in\K$. For $X,Y\in\K$ there are natural isomorphisms
\begin{equation}\label{eq:base-change-hom}
\Hom_{\D}(F_B^0X,F_B^0Y)
\cong\Hom_{\C}(X,Y\otimes B)
\cong\Hom_{\K}(X,Y\otimes B_{\K}).
\end{equation}
In particular $F^0_B|_{\K}$ is fully faithful if and only if $B_{\K}\cong\one$.
\end{proposition}

\begin{proof}
The locality criterion is \cite[Lemma~3.15]{DMNO13}. Explicitly, locality of $F_B(X)$ is equivalent to
\[
(\id_X\otimes m_B)\bigl((c_{B,X}c_{X,B})\otimes\id_B\bigr)=\id_X\otimes m_B.
\]
Precomposing with $\id_{X\otimes B}\otimes\eta_B$ gives $c_{B,X}c_{X,B}=\id_{X\otimes B}$, and the converse follows from the same identity. On $\K_B$, the tensor constraints of $F_B$ intertwine the braiding of $\C$ with the descended braiding of $\D$, so $F_B^0$ is braided.

The decomposition of $B_{\K}$ follows from semisimplicity. Since $\D$ is full in $\C_B$, free-module adjunction gives the first isomorphism in \eqref{eq:base-change-hom}. For a simple summand $Z$ of $B$ outside $\K$, rigidity and closure of $\K$ under tensor products and duals give
\[
\Hom_{\C}(X,Y\otimes Z) \cong\Hom_{\C}(Y^*\otimes X,Z)=0
\]
and thus only $B_{\K}$ contributes to $\Hom_{\C}(X,Y\otimes B)$. If $B_{\K}\cong\one$, its inclusion into $B$ is identified with $\eta_B$, and \eqref{eq:base-change-hom} shows that $F_B^0|_{\K}$ is fully faithful. Conversely, full faithfulness and free-module adjunction give
\[
\Hom_{\C}(X,B) \cong\Hom_{\D}(F_B^0X,F_B^0\one) \cong\Hom_{\K}(X,\one)
\]
for every simple $X\in\K$. Thus $\one$ occurs in $B_{\K}$ with multiplicity one, and every other simple object of $\K$ has multiplicity zero, and we conclude $B_{\K}\cong\one$.
\end{proof}

The object $B_{\K}$ has a natural subalgebra structure because the image of $B_{\K}\otimes B_{\K}\to B$ belongs to $\K$ and hence lies in $B_{\K}$. A full fusion subcategory $\E$ is \emph{Tannakian} if there is a braided tensor equivalence $\E\simeq\Rep(G)$ for some finite group $G$, where $\Rep(G)$ carries its ordinary symmetric braiding. Under this equivalence the \emph{regular algebra} of the subcategory corresponds to the function algebra $\CC^G$ with left translation. Proposition~\ref{prop:tannakian-base-change} describes
the algebra $B_{\K}$ when $\K$ is Tannakian. 

\subsection{Tannakian subcategories under a change of base}
\begin{proposition}\label{prop:tannakian-base-change}
Fix a symmetric equivalence
$\Phi:\E\xrightarrow{\sim}\Rep(G)$ for a Tannakian
subcategory $\E\subseteq\K_B$.
Let $A_{\E}$ be the regular algebra of $\E$, and let
$\E_B\subset\D$ be the full fusion subcategory generated
by $F_B^0(\E)$. Define
\[
F:\E\longrightarrow\E_B,
\qquad
F(X)=F_B^0(X),\quad F(f)=F_B^0(f).
\]
Then there is a subgroup $H\le G$, determined up to conjugacy, with the following properties.
\begin{enumerate}
\item There is a symmetric tensor equivalence $\Psi:\E_B\xrightarrow{\sim}\Rep(H)$ such that
\begin{equation}\label{eq:quasi commutant functor part 1}
\Psi\circ F \cong\res_H^G\circ\Phi
\end{equation}
as symmetric tensor functors.
\item Let $B_{\E}$ be the largest subobject of $B$ belonging to $\E$ (\cref{prop:centralizing-free}). With the algebra structure induced from $B$, the subobject $B_{\E}$ satisfies
\begin{equation}\label{eq:tannakian-part-base}
\Phi(B_{\E})\cong\CC^{G/H},\qquad \FPdim(\E_B)=|H|=\frac{|G|}{d_{\C}(B_{\E})}.
\end{equation}
\item Under $\Psi$, the algebra $F(A_{\E})$ corresponds to a
product of $[G:H]$ copies of the regular $H$-algebra.
In particular, the following conditions are equivalent:
\[
B_{\E}\cong\one;\qquad H=G;\qquad F\text{ is fully faithful};\qquad F(A_{\E})\text{ is connected}.
\]
\end{enumerate}
\end{proposition}

\begin{proof}
By \cref{prop:centralizing-free}, $F$ is braided. Every object of $\E_B$ is a direct summand of $F(X)$ for some $X\in\E$, since direct summands of such images are closed under direct sums, tensor products, and duals. Thus $F$ is dominant. Since $\E$ is symmetric, braidedness of $F$ implies that the monodromy between $F(X)$ and $F(Y)$ is the identity for every $X,Y\in\E$. This identity passes to direct summands, so $\E_B$ is symmetric. The dominant symmetric tensor functor $F$ has Tannakian source, and hence $\E_B$ is Tannakian by \cite[Lemma 2.49]{DGNO10}.

Choose a symmetric fiber functor $\omega_B:\E_B\to\Vec$. The composite $\omega_BF\Phi^{-1}$ is a symmetric fiber functor on $\Rep(G)$. Over $\CC$ every finite $G$-torsor is trivial, so this composite is tensor isomorphic to the usual forgetful functor $\omega_G$. Tannakian reconstruction therefore gives a finite group $H$, a symmetric tensor equivalence $\Psi:\E_B\to\Rep(H)$, and a homomorphism $\alpha:H\to G$ for which
\[
\Psi \circ F\cong\res_{\alpha}\Phi,
\]
where $\res_{\alpha}$ denotes restriction of representations along $\alpha$. To prove that $\alpha$ is injective, let $h\in\ker\alpha$. Then $h$ acts trivially on every representation in the image of $\res_{\alpha}$. By dominance, every $H$-representation is a direct summand of a representation in this image and hence $h$ acts trivially on every $H$-representation, including the faithful regular representation. Thus $h=1$. Identifying $H$ with $\alpha(H)\le G$ now gives (\ref{eq:quasi commutant functor part 1}). All symmetric fiber functors on $\E_B$ are isomorphic. Changing the comparison with $\omega_G$ conjugates $\alpha$ by an element of $G$. Therefore the subgroup $H\le G$ is determined up to conjugacy. This proves~(1).

Next, let $R$ be the right adjoint of $F:\E\to\E_B$. For $V\in\E$ we therefore have
\[
\Hom_{\E}(V,R(\one_{\E_B}))\cong\Hom_{\D}(FV,B)\cong\Hom_{\C}(V,B)\cong\Hom_{\E}(V,B_{\E}).
\]
These identifications respect the algebra structures supplied by the lax tensor structure of the right adjoint and by multiplication in $B$. Therefore $B_{\E}\cong R(\one_{\E_B})$ as algebras. Under $\Phi$, the algebra $R(\one_{\E_B})$ is identified with $\CC^{G/H}$ equipped with pointwise multiplication. This proves \eqref{eq:tannakian-part-base} as the subgroup case of the central-functor construction in \cite[Lemma 3.5 and Remark 3.23]{DMNO13}.

Finally, restriction of the left regular $G$-set to $H$ is the disjoint union of $[G:H]$ regular $H$-sets. The function algebra of this disjoint union is the asserted product and is connected exactly when $H=G$. The remaining equivalences follow from \eqref{eq:tannakian-part-base} and \cref{prop:centralizing-free}.
\end{proof}

Thus local base change restricts representations from $G$ to the subgroup $H$, whose coset function algebra is $\Phi(B_{\E})\cong\CC^{G/H}$. The entire realization survives as a full Tannakian subcategory precisely when $B_\E\cong\one$. Our upcoming numerical recognition theorem will identify the connected regular factors with Galois algebras over $B$.

\subsection{Non-degeneracy and the Drinfeld center}
The M\"uger center of $\C$ is $\cent(\C)=C_{\C}(\C)$ and the category $\C$ is \emph{non-degenerate} if $\cent(\C)=\Vec$. We write $\D^{\mathrm{rev}}$ for the same tensor category as $\D$ with reversed braiding, and $\boxtimes$ for the Deligne tensor product.

\begin{proposition}\label{prop:local-center}
Suppose that $\C$ is non-degenerate. Then $\D=\C_B^0$ is non-degenerate and there is a braided equivalence
\begin{equation}\label{eq:local-center-factorization}
\mathcal Z(\C_B)\simeq\C\boxtimes\D^{\mathrm{rev}}.
\end{equation}
Consequently,
\begin{equation}\label{eq:local-category-dimension}
\FPdim(\D)=\frac{\FPdim(\C)}{d_{\C}(B)^2},
\qquad d_{\C}(B)\le\sqrt{\FPdim(\C)}
\end{equation}
and equality holds if and only if $\D\simeq\Vec$.
\end{proposition}

\begin{proof}
The braided equivalence \eqref{eq:local-center-factorization}, the non-degeneracy of $\D$, and the dimension formula follow from \cite[Corollaries~3.30 and~3.32]{DMNO13}. The bound on $d_{\C}(B)$ follows from $\FPdim(\D)\ge1$, with equality precisely when $\D\simeq\Vec$.
\end{proof}
An algebra attaining this bound is called \emph{Lagrangian}. The factorization \eqref{eq:local-center-factorization} also shows that $\C$ and $\D$ have the same Witt class, since $\C\boxtimes\D^{\mathrm{rev}}$ is braided equivalent to the Drinfeld center $\mathcal Z(\C_B)$. 

\begin{remark}
Shimizu and Yadav give a dimension formula that also applies when $\C$ is degenerate.

\begin{proposition}\label{prop:local-dimension-general}
Let $B_{\mathrm{tr}}$ be the largest subobject of $B$ belonging to the M\"uger center $\cent(\C)$, equipped with its induced subalgebra structure. Then
\begin{equation}\label{eq:local-dimension-general}
\FPdim(\D)=\frac{\FPdim(\C)\,d_{\C}(B_{\mathrm{tr}})}{d_{\C}(B)^2}.
\end{equation}
Thus \eqref{eq:local-category-dimension} holds whenever $B_{\mathrm{tr}}\cong\one$, in particular when $\C$ is non-degenerate. If $\C$ is symmetric, then $B_{\mathrm{tr}}=B$ and $\D=\C_B$.
\end{proposition}

\begin{proof}
Since the regular $B$-module is simple, $B$ is simple as an algebra. Applying \cite[Theorem~1.1(2)]{YS26} to $\C^{\mathrm{rev}}$ to match our braiding convention gives \eqref{eq:local-dimension-general}, with $B_{\mathrm{tr}}$ as the transparent subalgebra. If $\C$ is non-degenerate, connectedness gives $B_{\mathrm{tr}}\cong\one$. If $\C$ is symmetric, $B_{\mathrm{tr}}=B$ and every $B$-module is local.
\end{proof}
\end{remark}

\subsection{Automorphisms of the base and restriction of automorphisms}
Automorphisms of the base algebra $B$ act on $\D=\C_B^0$ by braided tensor autoequivalences. Put $\Gamma=\Aut_{\alg,\C}(B)$. For $\beta\in\Gamma$, define
\begin{equation}\label{eq:base-twist}
T_\beta(M,\mu_M)=\bigl(M,\mu_M(\id_M\otimes\beta^{-1})\bigr),
\end{equation}
with the same underlying maps on morphisms.

\begin{proposition}\label{prop:base-automorphism-sequence}
The functors $T_\beta$ give a coherent action of $\Gamma$ on $\D$ by braided tensor autoequivalences. For a connected \etal\ inclusion $i:B\into A$, let $\Aut_{\alg,\C}(A;B)$ consist of automorphisms of $A$ preserving the subalgebra $i(B)$. There is an exact sequence of groups
\begin{equation}\label{eq:general-base-restriction}
1\longrightarrow\Aut_{\alg,\D}(A)\longrightarrow\Aut_{\alg,\C}(A;B)\xrightarrow{\ \mathrm{res}\ }\Stab_{\Gamma}([A])\longrightarrow1
\end{equation}
for $[A]$ the isomorphism class of $A$ as an algebra in $\D$, the stabilizer is for the action $T_\beta$, and $\mathrm{res}(\phi)=\beta$ means $\phi i=i\beta$.
\end{proposition}
\begin{proof}
The balancing maps for $T_\beta M$ and $T_\beta N$ (the defining coequalizer maps) are
\[
(\mu_M\otimes\id_N)u_\beta,\qquad(\id_M\otimes\lambda_N)u_\beta,\,\,\,\textrm{ for }\,\,\,\,
u_\beta=\id_M\otimes\beta^{-1}\otimes\id_N.
\]
Since $u_\beta$ is invertible, these maps determine the same coequalizer as the original balancing maps. The induced right $B$-action on this quotient is the original action twisted by $\beta^{-1}$, giving canonical tensor isomorphisms
\[
T_\beta M\otimes_BT_\beta N\cong T_\beta(M\otimes_BN).
\]
The unit isomorphism $B\to T_\beta B$ is $\beta^{-1}$. Naturality of the braiding shows that locality is preserved and that these tensor isomorphisms preserve the descended braiding. Composition of twists gives $T_\beta T_\gamma\cong T_{\beta\gamma}$, with the coherent isomorphisms induced by the same quotient maps.

As an algebra over $B$, $T_\beta A$ has the original underlying algebra $A$ and structure map $i\beta^{-1}$. An algebra isomorphism $\phi:T_\beta A\to A$ in $\D$ is therefore an algebra automorphism of the underlying $A$ in $\C$ satisfying
\[
\phi i\beta^{-1}=i,\quad\text{or equivalently}\quad\phi i=i\beta.
\]
Thus $\beta$ extends to an automorphism of $A$ if and only if $T_\beta A\cong A$ as algebras in $\D$. This proves the image and surjectivity claims in \eqref{eq:general-base-restriction}. The kernel of the restriction map consists exclusively of those automorphisms fixing $B$ pointwise, namely $\Aut_{\alg,\D}(A)$.
\end{proof}

When $A$ is the regular algebra of a Tannakian subcategory $\E_A\subset\D$, a braided tensor autoequivalence of $\D$ fixes $[A]$ if and only if it preserves $\E_A$. This follows because $A$ generates $\E_A$ and the regular algebra of $\E_A$ is unique up to algebra isomorphism. Thus the stabilizer in \eqref{eq:general-base-restriction} is the stabilizer of $\E_A$. For successive Galois extensions, \cref{thm:restriction} will also show that every automorphism of the upper algebra preserves the intermediate base. 

\section{Recognition over an algebra}
\label{sec:recognition}
We first establish a recognition criterion in the braided fusion category $\C$, which we then apply in $\D=\C_B^0$ to study Galois extensions over the prescribed base $B$.

\subsection{The multiplicity bound}
Let $A$ be a connected \etal\ algebra in $\C$. The constructions of \cref{sec:local-structure}, applied to $(\C,A)$, give a central tensor functor
\begin{equation}\label{eq:free}
F_A:\C\longrightarrow\C_A,\qquad X\longmapsto (X\otimes A, \id_X\otimes m_A).
\end{equation}
The target $\C_A$ has simple unit $A$, and $F_A$ preserves Frobenius--Perron dimension. These facts give the numerical bound used in reconstruction.

\begin{lemma}\label{lem:multiplicity}
For every simple $X\in\C$, put $m_X=\dim\Hom_{\C}(X,A)$. Then
\[
m_X\le d_{\C}(X),\qquad
\dim\End_{\C}(A)\le d_{\C}(A).
\]
Equality in the second inequality holds if and only if $m_X=d_{\C}(X)$ for every $X$ with $m_X>0$.
\end{lemma}

\begin{proof}
Free-module adjunction and rigidity give
\[
m_X=\dim\Hom_{\C}(\one,X^*\otimes A)
=\dim\Hom_{\C_A}(A,F_A(X^*)).
\]
This is the multiplicity of the simple unit of $\C_A$ in an object of dimension $d_{\C}(X)$. Every simple has positive Frobenius--Perron dimension, so this multiplicity is at most $d_{\C}(X)$. Decomposing $A$ into simple objects now gives
\begin{equation}\label{eq:basic-defect}
d_{\C}(A)-\dim\End_{\C}(A)
=\sum_{X\in\Irr(\C)}m_X\bigl(d_{\C}(X)-m_X\bigr).
\end{equation}
Every summand is nonnegative and the assertion follows.
\end{proof}

\begin{definition}\label{def:defect-module}
Let $A$ be a connected \etal\ algebra in $\C$. Its \emph{defect} is
\[
\Delta_{\C}(A)=d_{\C}(A)-\dim\End_{\C}(A)\geq 0.
\]
Write $\Delta(A)$ when the ambient category is clear. The \emph{defect module} of $A$ is the subobject
\[
W_A=\bigcap_{f\in\Hom_{\C_A}(F_A(A),A)}\ker f \qquad\text{in }\C_A,
\]
where $F_A(X)=X\otimes A$. Since $A$ is the simple tensor unit of $\C_A$, $W_A$ is the sum of the isotypic components of $F_A(A)$ corresponding to simple $A$-modules other than $A$.
\end{definition}

\subsection{Galois algebras}
\begin{theorem}\label{thm:recognition}
Let $A$ be a connected \etal\ algebra in a braided fusion category $\C$. The following conditions are equivalent:
\begin{itemize}
\item[(i)] $\Delta(A) = 0$; 
\item[(ii)] the fusion subcategory $\langle A\rangle$ generated by $A$ is Tannakian and $A$ is its regular function algebra;
\item[(iii)] there exist a finite group $G$ and a fully faithful braided tensor functor $J:\Rep(G)\to\C$ such that $J(\CC^G)\cong A$ as algebras;
\item[(iv)] a finite group $G$ acts on $A$ by algebra automorphisms, $A^G=\one$, and the map
\begin{equation}\label{eq:torsor}
\can_A:A\otimes A\longrightarrow\bigoplus_{g\in G}A,
\qquad (\can_A)_g=m(\id\otimes g),
\end{equation}
is an isomorphism.
\end{itemize}
When these conditions hold, the action identifies $G$ with $\Aut_{\alg,\C}(A)$, and $|G|=d_{\C}(A)$. The subcategory $\langle A\rangle$ consists of the objects trivialized by $F_A$.
\end{theorem}

For a Tannakian fusion category $\E\simeq\Rep(G)$, the regular algebra corresponds to
$\CC^G=\operatorname{Fun}(G,\CC)$ with pointwise multiplication and left translation. Its underlying object is
\[
\bigoplus_{X\in\Irr(\E)}d_{\E}(X)X,
\]
and its Frobenius--Perron dimension is $\FPdim(\E)=|G|$.

\begin{proof}
Write $F_A:\C\to\C_A$ for the free-module functor. The tensor unit of $\C_A$ is $A$, and connectedness gives $\End_{\C_A}(A)=\CC$. 

\smallskip
\noindent\emph{$(i)\Rightarrow(ii)$.}
By Definition~\ref{def:defect-module}, $F_A(A)\cong A^{\oplus m}\oplus W_A$ in $\C_A$. By adjunction,
\[
m=\dim_{\CC}\Hom_{\C_A}(F_A(A),A)=\dim_{\CC}\End_{\C}(A).
\]
Since $F_A$ preserves Frobenius--Perron dimension, $\FPdim_{\C_A}(W_A)=\Delta_{\C}(A)$. Thus $\Delta_{\C}(A)=0$ if and only if $F_A(A)$ is a sum of copies of $A$, that is, if and only if $A$ is self-trivializing. The right adjoint of $F_A$ is the exact forgetful functor, and its value on the tensor unit is $A$. By \cite[Propositions~6.7 and~6.9]{BN11}, self-trivialization is equivalent to normality of $F_A$. In the fusion setting, normality means that whenever $F_A(X)$ contains
$A$ for a simple $X$, $F_A(X)$ is a direct sum of copies of $A$. Under hypothesis~(i), the kernel $\K$ of $F_A$ is therefore $\langle A\rangle$, and each simple $X\in\K$ occurs in $A$ with
multiplicity $d_{\C}(X)$. The restriction of $F_A$ to $\K$ takes values in the trivial objects of $\C_A$ and hence defines a faithful strong tensor functor
\[
\omega:\K\longrightarrow\Vec,
\qquad
\omega(X)=\Hom_{\C_A}(A,F_A(X)).
\]
The braided central lift of $F_A$, together with naturality
and the unit axiom for its half-braiding, gives
\[
\omega(c_{X,Y})\omega_2(X,Y)(f\otimes g)
=\omega_2(Y,X)(g\otimes f)
\]
for $f\in\omega(X)$ and $g\in\omega(Y)$, where $\omega_2$
is the tensor constraint of $\omega$. Thus $\omega$ is
symmetric. Now Tannakian reconstruction gives $\K\simeq\Rep(G)$ for a finite group $G$. Every simple $X\in\K$ occurs in $A$ with multiplicity $d_{\C}(X)$, so
\[
d_{\C}(A) =\sum_{X\in\Irr(\K)}d_{\C}(X)^2 =\FPdim(\K)=|G|.
\]
Under this equivalence, $A$ is a commutative separable $G$-algebra, hence the function algebra $\CC^S$ of a finite $G$-set $S$. Connectedness makes $S$ transitive, and $|S|=|G|$ makes $S$ a regular $G$-set. Thus $A$ is the regular function algebra of $\langle A\rangle$, proving (ii).

\smallskip
\noindent\emph{$(ii)\Rightarrow(iii)$.} Compose a symmetric tensor equivalence $\Rep(G)\simeq\langle A\rangle$ with the inclusion $\langle A\rangle\hookrightarrow\C$.

\smallskip
\noindent\emph{$(iii)\Rightarrow(iv)$.}
The right translations
\[
(R_gf)(x)=f(xg),\qquad g,x\in G,
\]
act on $\CC^G$ by equivariant algebra automorphisms, satisfy $R_gR_h=R_{gh}$, and have common fixed algebra $\CC$.  An algebra isomorphism $\theta:J(\CC^G)\xrightarrow{\sim}A$ defines an action of $G$ 
\[
G\longrightarrow\Aut_{\alg,\C}(A), \qquad g\longmapsto\rho_g :=\theta\circ J(R_g)\circ\theta^{-1}.
\]
Since $R_gR_h=R_{gh}$, we have $\rho_g\rho_h=\rho_{gh}$ and $\rho_e=\id_A$. Moreover, exactness of $J$ gives $A^G\cong J((\CC^G)^G)=J(\CC)\cong\one$. For $\CC^G$, the canonical map is pullback along the bijection
\[
G\times G\longrightarrow G\times G,\qquad(x,g)\longmapsto(x,xg).
\]
Applying $J$ shows that $\can_A$ in \eqref{eq:torsor} is an isomorphism, proving (iv).

\smallskip
\noindent\emph{$(iv)\Rightarrow(i)$.}
Compose the $g$-th component of $\can_A$ with $g^{-1}$, obtaining an isomorphism $\Psi$ with components
\[
\Psi_g =g^{-1}\circ m(\id\otimes g) =m(g^{-1}\otimes\id).
\]
Give $A\otimes A$ its right $A$-action on the second factor and each target summand its regular right action.
Then $\Psi$ is right $A$-linear and hence $F_A(A)\cong A^{\oplus|G|}$ in $\C_A$. Adjunction and connectedness give
\[
\dim_{\CC}\End_{\C}(A) =\dim_{\CC}\Hom_{\C_A}(F_A(A),A) =|G|.
\]
Taking Frobenius--Perron dimensions in \eqref{eq:torsor} also gives $d_{\C}(A)^2=|G|d_{\C}(A)$ and hence $d_{\C}(A)=|G|$, giving (i).

Every $G$-equivariant algebra automorphism of $\CC^G$ is a right translation. Since $A\cong J(\CC^G)$, full
faithfulness of $J$ gives
\[
|\Aut_{\alg,\C}(A)| =|\Aut_{\alg,\Rep(G)}(\CC^G)| =|G|=d_{\C}(A).
\]
For an action satisfying (iv), the homomorphism $G\to\Aut_{\alg,\C}(A)$ is injective. Otherwise two components of $\can_A$ would coincide, contradicting surjectivity. Since both groups have order $d_{\C}(A)$, this homomorphism is an isomorphism. Finally, $\K=\langle A\rangle$ shows that an object $X\in\C$ belongs to $\langle A\rangle$ precisely when $F_A(X)$ is a direct sum of copies of $A$.
\end{proof}

\begin{definition}\label{def:galois}
A connected \etal\ algebra satisfying the equivalent conditions of \cref{thm:recognition} is called a \emph{Galois algebra}. An inclusion $B\into A$ of connected \etal\ algebras in $\C$ is a \emph{Galois extension} if $A$ is Galois in $\C_B^0$. Write $\Gal(A/B)=\Aut_{\alg,\C}(A\mid B)$.
\end{definition}

\begin{remark}
\label{rem:defect-normal}
Continue notation from the definition, and write $\D=\C_B^0$. Applying \cref{def:defect-module} in $\D$ gives the defect module $W_A$ of $A/B$, with
\[
\FPdim_{\D_A}(W_A)=\Delta_{\D}(A).
\]
By \cref{thm:recognition}, $A/B$ is Galois if and only if $W_A=0$. Equivalently, $F_A(A)=A\otimes_B A$ is a direct sum of copies of the unit $A$ of $\D_A$. This is the self-trivializing condition of Brugui\`eres and Natale, which is equivalent to normality of $F_A:\D\to\D_A$ \cite[Proposition~6.7]{BN11}.
\end{remark}


\begin{corollary}\label{cor:relative}
For a connected \etal\ algebra $B$ in $\C$ and a finite group $G$, the following are equivalent:
\begin{enumerate}
\item there is a Galois extension $B\into A$ with $\Gal(A/B)\cong G$;
\item there is a fully faithful braided tensor functor $\Rep(G)\to\C_B^0$.
\end{enumerate}
For such an extension,
\begin{equation}\label{eq:relative-equality}
|G|=d_B(A)=\dim\End_B(A).
\end{equation}
Isomorphism classes of Galois algebras over $B$ are in bijection with the Tannakian fusion subcategories of $\C_B^0$ via $A\mapsto\langle A\rangle$.
\end{corollary}

\begin{proof}
Put $\D=\C_B^0$. By \cref{prop:local-transitivity},
connected \etal\ algebras in $\D$ correspond to connected
\etal\ algebras over $B$ in $\C$. Explicitly, an algebra
$(A,\bar m,i)$ in $\D$ has multiplication and unit in $\C$
given by
\[
m_A=\bar m\circ q_{A,A},
\qquad
\eta_A=i\circ\eta_B,
\]
where $\bar m:A\otimes_B A\to A$, $i:B\to A$, and $q_{A,A}:A\otimes A\to A\otimes_B A$ is the canonical
map defining the tensor product over $B$. Since $B$ is the simple tensor unit of $\D$, the nonzero map $i$ is a monomorphism, and exactness of the forgetful functor gives a monomorphism in $\C$ as well. An algebra automorphism of $A$ in $\D$ is precisely an algebra automorphism in $\C$ fixing $i:B\into A$ and hence
\[
\Aut_{\alg,\D}(A) =\Aut_{\alg,\C}(A\mid B)=\Gal(A/B).
\]
Suppose first that $B\into A$ is Galois with $\Gal(A/B)\cong G$. By definition, $A$ is Galois in $\D$. \cref{thm:recognition} therefore gives a fully faithful braided tensor functor
\[
J:\Rep(G)\longrightarrow\D, \qquad J(\CC^G)\cong A.
\]
Conversely, let $J:\Rep(G)\to\D$ be fully faithful and braided, and give $A=J(\CC^G)$ its induced algebra structure. The functor preserves commutativity and separability, and full faithfulness gives
\[
\Hom_{\D}(B,A) \cong\Hom_{\Rep(G)}(\CC,\CC^G)=\CC.
\]
Thus $A$ is connected \etal\ in $\D$, and its unit defines a connected \etal\ extension $B\into A$ in $\C$.
By \cref{thm:recognition} this extension is Galois, with
\[
\Gal(A/B) \cong\Aut_{\alg,\Rep(G)}(\CC^G) \cong G,
\]
where right translations identify $G$ with the equivariant algebra automorphisms of $\CC^G$. Moreover, $\CC^G$ contains every irreducible representation, so $\langle A\rangle_{\D}=J(\Rep(G))$, and \eqref{eq:dimension-ratio} now yields
\[
|G|=d_{\D}(A)=d_B(A)=\dim_{\CC}\End_B(A).
\]
Finally, each Tannakian subcategory $\E\subset\D$ determines a unique regular algebra up to algebra isomorphism. Indeed, fix a symmetric equivalence $\E\simeq\Rep(H)$. Any such algebra becomes the function algebra of a transitive $H$-set of cardinality $|H|$, which must be the regular $H$-set. Thus the choice is unique up to isomorphism in $\E$, and hence over $B$. The regular algebra generates $\E$, while every Galois algebra is regular in its generated subcategory by Theorem~\ref{thm:recognition}. These two assignments are therefore inverse.
\end{proof}


\subsection{The subgroup correspondence and fixed objects}
For an algebra inclusion $i:B\into A$, an \emph{intermediate algebra} is a factorization
\[
B\into E\xrightarrow{j}A
\]
of $i$ by unital algebra maps that are monomorphisms in $\C$. Two such factorizations represent the same intermediate algebra if there is an algebra isomorphism $\phi:E\xrightarrow{\sim}E'$ satisfying $j'\phi=j$.

\begin{proposition}\label{prop:correspondence} 
Let $B\into A$ be Galois with group $G=\Aut_{\alg,\C}(A\mid B)$. All intermediate algebras are connected \etal, and
\[
H\longmapsto A^H,\qquad E\longmapsto\Aut_{\alg,\C}(A\mid E)
\]
are inverse order-reversing bijections between subgroups of $G$ and intermediate algebras. Moreover,
\begin{align}
d_B(A^H)&=[G:H],\label{eq:fixed-degree}\\
\Aut_{\alg,\C}(A^H\mid B)&\cong N_G(H)/H.\label{eq:normalizer}
\end{align}
The extension $A^H\into A$ is Galois with group $H$. The extension $B\into A^H$ is Galois if and only if $H\trianglelefteq G$, in which case its group is $G/H$.
\end{proposition}

\begin{proof}
In $\D=\C_B^0$, a full fusion subcategory is closed under subobjects and contains all maps between its objects. Every algebra subobject of $A$ therefore belongs to $\langle A\rangle\simeq\Rep(G)$, including its multiplication and unit. Fix an intermediate algebra $B\hookrightarrow E\hookrightarrow A$, and let $S\subseteq\CC^G$ be the corresponding $G$-stable subalgebra under $\langle A\rangle_{\D}\simeq\Rep(G)$. Subalgebras of $\CC^G$ are function algebras on partitions of $G$. Invariance under left translation makes the equivalence class of $1$ a subgroup $H$ and all classes are its left translates $xH$, thus $S$ consists of the functions on $G$ that are constant on each coset $xH$. Pullback along $G\to G/H$ therefore identifies $S$ with $\CC^{G/H}$, with pointwise multiplication and the left $G$-action
\[
(g\cdot f)(xH)=f(g^{-1}xH).
\]
The condition of being constant on these cosets is equivalent to $R_hf=f$ for every $h\in H$, so this is the fixed algebra $A^H$. Let $e_{xH}$ denote the characteristic function of the coset $xH$. The map
\[
s(e_{xH})=e_{xH}\otimes e_{xH}
\]
is a $G$-equivariant bimodule section of multiplication, proving separability. Since $G$ acts transitively on $G/H$, the invariant functions are constant, proving connectedness. For $n\in N_G(H)$, define
\[
(\rho_{nH}f)(xH)=f(xnH).
\]
This is a well-defined $G$-equivariant algebra automorphism depending only on $nH$, and $\rho_{nH}\rho_{mH}=\rho_{nmH}$. Conversely, every equivariant algebra automorphism is pullback along a $G$-equivariant permutation of $G/H$. Such a permutation is determined by the image $nH$ of $H$. Equality of stabilizers gives $nHn^{-1}=H$, so $n\in N_G(H)$, and equivariance determines the permutation as $xH\mapsto xnH$. The kernel of $n\mapsto\rho_{nH}$ is $H$. Thus
\[
\Aut_{\alg,\C}(A^H\mid B)\cong\Aut_{\alg,\Rep(G)}(\CC^{G/H})\cong N_G(H)/H
\]
which is \eqref{eq:normalizer}. Modules over $\CC^{G/H}$ in $\Rep(G)$ identify with $H$-representations by taking the component at the coset $H$. Under this equivalence, $A$ becomes the regular $H$-algebra $\CC^H$, while the base $A^H$ becomes the tensor unit. Thus $A^H\into A$ is Galois with group $H$. Finally, if $A^H/B$ is Galois, then \eqref{eq:normalizer} gives
\[
[N_G(H):H]=[G:H],
\]
so $H\trianglelefteq G$. Conversely, if $H\trianglelefteq G$, then $\CC^{G/H}$ is the regular algebra of $\Rep(G/H)$, viewed in $\Rep(G)$ by inflation. Thus $A^H/B$ is Galois by \cref{thm:recognition} applied in $\D$.
\end{proof}

\begin{proposition}\label{prop:fixed-recognition}
Suppose $\D=\C_B^0$ is pseudo-unitary. For any connected \etal\ $B\into A$, let $G=\Aut_{\alg,\C}(A\mid B)$. Then $G$ is finite, and the following are equivalent:
\begin{enumerate}
\item[(i)] $B\into A$ is Galois;
\item[(ii)] $A^G=B$;
\item[(iii)] the subgroup and fixed-algebra assignments in \cref{prop:correspondence} are inverse bijections on the entire intermediate-algebra interval.
\end{enumerate}
\end{proposition}
\begin{proof}
The convolution calculation for connected \etal\ algebras gives finiteness of $G$, linear independence of the elements of $G$ in $\End_{\D}(A)$, and categorical traces $\tr_A(g)=0$ for $g\ne1$, whereas $\tr_A(1)=d_{\D}(A)$ \cite[Propositions 3--4]{BD20}. Here the usual separability convention agrees with nondegeneracy of the canonical trace pairing. The regular right module is simple, and the pairing is nonzero because $d_{\D}(A)>0$. Its radical is a right ideal and is therefore zero. Averaging over $G$ and taking the positive spherical trace gives
\[
d_{\D}(A^G)=d_{\D}(A)/|G|.
\]
Thus (ii) gives $|G|=d_{\D}(A)$. Linear independence and \cref{lem:multiplicity} imply
\[
|G|\le\dim\End_{\D}(A)\le d_{\D}(A),
\]
so equality holds and the extension is Galois. The implication (i)$\Rightarrow$(iii) is \cref{prop:correspondence}, and (iii)$\Rightarrow$(ii) follows by applying the correspondence to the base.
\end{proof}

\subsection{Field extensions}
\label{sec:classical-fields}
We can recover the setting of classical finite separable extensions by considering sets of embeddings into a finite Galois extension. Take $k$ to be an arbitrary field, let $M/k$ be a finite Galois extension, put $\Gamma=\Gal(M/k)$, and take $\C=\Rep_{\CC}(\Gamma)$. For an intermediate field $E$, define
\[
H_E=\Gal(M/E),\qquad X_E=\Hom_{k\text{-alg}}(E,M)\cong\Gamma/H_E,\qquad A_E=\CC^{X_E}.
\]
The algebra $A_E$ has pointwise multiplication and a $\Gamma$-action
\[
(\gamma\cdot f)(x)=f(\gamma^{-1}\circ x), \qquad \gamma\in\Gamma,\quad f\in A_E,\quad x\in X_E.
\]
An inclusion $F\subseteq E$ induces, by restriction of embeddings and pullback, an inclusion $A_F\hookrightarrow A_E$.  In particular, $A_k=\one$.

\begin{proposition}\label{prop:classical-fields}
The assignment
\[
T\longmapsto \Phi(T):=\CC^{\Hom_{k\text{-alg}}(T,M)}
\]
defines an equivalence of the category of finite \etal\ $k$-algebras split by $M$ with the category of commutative separable algebra objects in $\C$. Under this equivalence, fields correspond to connected \etal\ algebras. For $k\subseteq F\subseteq E\subseteq M$, there is a symmetric tensor equivalence
\begin{equation}\label{eq:symm tensor equiv}
\C_{A_F}^0=\C_{A_F}\simeq\Rep_{\CC}(H_F)
\end{equation}
under which $A_E$ corresponds to $\CC^{H_F/H_E}$, and we have
\[
\begin{aligned}
d_{A_F}(A_E)&=[E:F],\qquad \Aut_{\alg,\C}(A_E\mid A_F)\cong\Aut_F(E)\cong N_{H_F}(H_E)/H_E.
\end{aligned}
\]
Moreover, $A_F\hookrightarrow A_E$ is Galois in the sense of \cref{def:galois} if and only if the extension $E/F$ is Galois.
\end{proposition}

\begin{proof}
The assignment $T\mapsto\Hom_{k\text{-alg}}(T,M)$ provides a contravariant equivalence between finite \etal\ $k$-algebras split by $M$ and finite $\Gamma$-sets \cite[Theorem~8.22]{MilneFT}. The function-algebra construction is a second contravariant equivalence, from finite $\Gamma$-sets to commutative separable algebras in $\Rep_{\CC}(\Gamma)$, and $\Phi$ is the composition of these two contravariant equivalences; for $u:T\to T'$ we have $(\Phi(u)f)(x)=f(x\circ u)$. The algebra $T$ is a field if and only if $\Gamma$ acts transitively on $\Hom_{k\text{-alg}}(T,M)$ i.e. every $\Gamma$-invariant function $f:\Hom_{k\text{-alg}}(T,M)\to\CC$ is constant, or
\[
\dim_{\CC}\Hom_{\C}(\one,\Phi(T))=1,
\]
which is the definition of connectedness of $\Phi(T)$.

Since $\C$ is symmetric, every $A_F$-module is local. For an $A_F$-module $V$, let $V_{H_F}=V\cdot\delta_{H_F}$, where $\delta_{H_F}$ is the characteristic function of the coset $H_F$. The functor $V\mapsto V_{H_F}$ gives \cref{eq:symm tensor equiv} and sends $A_E$ to $\CC^{H_F/H_E}$, yielding the remaining dimension and automorphism formulas. Finally, Frobenius reciprocity gives
\[
\dim_{\CC}\End_{\C_{A_F}^0}(A_E)=|H_E\backslash H_F/H_E|
\]
and hence
\[
\Delta_{\C_{A_F}^0}(A_E) =[H_F:H_E]-|H_E\backslash H_F/H_E|,
\]
which vanishes if and only if $H_E$ fixes every coset in $H_F/H_E$, equivalently when $H_E\trianglelefteq H_F$. The final claim now follows from \cref{thm:recognition}.
\end{proof}

We also get the canonical maps. For $E/F$ Galois, $G=\Gal(E/F)$, the isomorphism
\[
E\otimes_F E\longrightarrow\prod_{\sigma\in G}E, \qquad a\otimes b\longmapsto(a\,\sigma(b))_{\sigma\in G},
\]
is carried by $\Phi$ to
\[
A_E\otimes_{A_F}A_E\longrightarrow\bigoplus_{\sigma\in G}A_E,
\qquad \bigl(m_{A_E}(\id\otimes R_\sigma)\bigr)_{\sigma\in G},
\]
where
\[
(R_\sigma f)(x)=f(x\circ\sigma), \qquad R_\sigma R_\tau=R_{\sigma\tau}.
\]
Indeed, $\Phi$ identifies relative tensor products with function algebras on compatible pairs of embeddings.
Thus this is the canonical map in \cref{thm:recognition}. The subgroup correspondence of \cref{prop:correspondence} recovers the classical correspondence
\[
U\longmapsto E^U,
\qquad
L\longmapsto\operatorname{Gal}(E/L),
\]
between subgroups $U\leq G$ and intermediate fields $F\subseteq L\subseteq E$. The equality of algebras uses the inclusion induced by restriction of embeddings. The Galois closure construction likewise recovers the normal closure of a finite separable extension. For $F\subseteq E\subseteq M$, put
\[
N=\bigcap_{h\in H_F}hH_Eh^{-1}, \qquad\widetilde E=M^N.
\]
Then $\widetilde E$ is the normal closure of $E/F$ inside $M$, and \cref{thm:closure} applied in $\C_{A_F}^0$ identifies $A_{\widetilde E}$ as the Galois closure of $A_E/A_F$. Similarly, if $E_1/F$ and $E_2/F$ are Galois, the compositum formula of \cref{thm:compositum} becomes
\[
\Gal(E_1E_2/F) \cong \Gal(E_1/F) \times_{\Gal(E_1\cap E_2/F)} \Gal(E_2/F).
\]
The multiplication map $E_1\otimes_F E_2\to E_1E_2$ selects the corresponding connected factor of the tensor product $A_{E_1}\otimes_{A_F}A_{E_2}$, and centralization is automatic because $\C$ is symmetric.

Finally, suppose that both $F/k$ and $E/F$ are Galois, and put $Q=\Gal(F/k)$. For $q\in Q$, define $q(E)=\gamma(E)$ using any lift $\gamma\in\Gamma$ of $q$, which is independent of the choice of lift because $E/F$ is Galois. The restriction sequence (\ref{eq:stabilizer-exact}) of \cref{thm:restriction} then becomes
\[
1\longrightarrow\Gal(E/F) \longrightarrow\Aut_k(E)\xrightarrow{\mathrm{res}}
\{q\in Q:q(E)=E\}\longrightarrow1.
\]
\cref{thm:defect} specializes to
\[
\Delta_{\C}(A_E)=\sum_{q\in Q}\bigl([E:F]-[E\cap q(E):F]\bigr).
\]
Each summand is nonnegative, and the sum vanishes precisely when $\gamma(E)=E$ for every $\gamma\in\Gamma$. This is equivalent to normality of $E/k$, and hence to $E/k$ being Galois, since $E/k$ is separable. For any finite separable extension $E/k$, let $M/k$ be its normal closure. The construction above gives a connected \etal\ algebra
\[
A_E=\CC^{\Hom_{k\text{-alg}}(E,M)} \quad\text{in}\quad
\Rep_{\CC}(\Gal(M/k)),
\]
with $d_{\C}(A_E)=[E:k]$ and $\Aut_{\alg,\C}(A_E)\cong\Aut_k(E)$. Moreover, $A_E$ is Galois if and only if $E/k$ is Galois.

\section{Galois closures and prescribed quotient maps}
\label{sec:closures}
\subsection{When a closure exists}
The monodromy of objects $X,Y$ in braided $\C$ is the endomorphism $c_{Y,X}c_{X,Y}$ of $X\otimes Y$, and the objects $X$, $Y$ are said to centralize one another if this endomorphism is the identity. Two fusion subcategories centralize one another if all their objects do so. 

\begin{definition}
A \emph{Galois closure} of a connected \etal\ algebra $R$ is an algebra inclusion $u:R\hookrightarrow R^{\mathrm{cl}}$ with $R^{\mathrm{cl}}$ Galois, such that every algebra inclusion $i:R\hookrightarrow A$ with $A$ Galois admits a factorization
\[
i=j\circ u
\]
for some algebra inclusion $j:R^{\mathrm{cl}}\hookrightarrow A$.
\end{definition}

\begin{theorem}\label{thm:closure}
Let $R$ be a connected \etal\ algebra in a braided fusion category $\C$. The following conditions are equivalent:
\begin{enumerate}
\item[(i)] $R$ embeds as an algebra into a Galois algebra in $\C$;
\item[(ii)] $\langle R\rangle$ is Tannakian;
\item[(iii)] $c_{R,R}^2=\id_{R\otimes R}$.
\end{enumerate}
If these conditions hold, fix a symmetric tensor equivalence
\[
\Phi:\langle R\rangle\xrightarrow{\sim}\Rep(G),
\]
where $G$ is finite. Then $\Phi(R)\cong\CC^{G/H}$ as algebras for a subgroup $H\le G$ satisfying $\bigcap_{g\in G}gHg^{-1}=1$. Let $R^{\cl}$ be the regular algebra of $\langle R\rangle$, so that $\Phi(R^{\cl})\cong\CC^G$, and let $u:R\into R^{\cl}$ correspond to pullback along $G\to G/H$. For every algebra inclusion $i:R\into A$ with $A$ Galois, there is an algebra inclusion $j:R^{\cl}\into A$ satisfying $j\circ u=i$. The inclusion $u:R\into R^{\cl}$ is called \emph{the} Galois closure of $R$ and is unique up to algebra isomorphism over $R$. If $n=d_{\C}(R)$, then
\begin{equation}\label{eq:closure-bound}
n\in\mathbb N,\qquad d_{\C}(R^{\cl})=|G|\le n!.
\end{equation}
\end{theorem}

\begin{proof}
If $R\into A$ and $A$ is Galois, then $R$ belongs to the full Tannakian subcategory $\langle A\rangle$ and hence $\langle R\rangle$ is Tannakian, proving (i)$\Rightarrow$(ii). Condition (ii) implies (iii).

If (iii) holds, the hexagon axioms and naturality show that the objects centralizing $R$ contain its tensor powers, duals, and direct summands. Applying this observation in both variables shows that $\langle R\rangle$ is symmetric. By the structure theorem for symmetric fusion categories over $\CC$, $\langle R\rangle$ has the form $\Rep(G,z)$, where the central involution $z$ gives parity of a super fiber functor. The image of $R$ is a finite-dimensional separable supercommutative algebra. Note that the ideal generated by the odd part is nilpotent, whereas the underlying separable algebra has zero radical, so the odd part of the image of $R$ is zero. Thus $z$ acts trivially on $R$ and since $R$ generates the category $z$ acts trivially on every object and hence the category is Tannakian (we have used the symmetric-category structure theorem in \cite[Section 9.9]{EGNO15}). In $\Rep(G)$, connectedness and separability identify $R$ with the function algebra on a transitive set $G/H$. The kernel of this permutation representation is the core of $H$. Since $R$ generates all of $\Rep(G)$, the core is trivial. Pullback along $G\to G/H$ embeds $R$ into $\CC^G$, proving existence and (i).

Next, fix the closure inclusion $u:R\into R^{\cl}$. Given an algebra inclusion $i:R\into A$ with $A$ Galois, we show that there is an algebra inclusion $j:R^{\cl}\into A$ satisfying $j\circ u=i$. The inclusion $\langle R\rangle\subset\langle A\rangle$ corresponds under symmetric tensor equivalences to inflation along an epimorphism $\alpha:G'\onto G$. The algebra inclusion $i$ corresponds to pullback along a $G'$-equivariant map $f:G'\to G/H$, where $G'$ acts on $G/H$ through $\alpha$. Choose $a\in G$ with $f(1)=aH$. Equivariance gives
\[
f(x)=\alpha(x)aH.
\]
Define $\ell:G'\to G$ by $\ell(x)=\alpha(x)a$. This map is equivariant and surjective, and $q\circ\ell=f$, where $q:G\to G/H$ is the quotient map. Pullback along $\ell$ therefore gives an algebra inclusion $j:R^{\cl}\into A$ satisfying
\[
j\circ u=\ell^*q^*=(q\circ\ell)^*=f^*=i
\]
for the induced precompositions $q^*:\CC^{G/H}\longrightarrow\CC^G$ and $\ell^*:\CC^G\longrightarrow\CC^{G'}$. Different choices of $a$ can give different factorizations. Any two Galois closures of $R$ admit algebra inclusions into one another over $R$. Their Frobenius--Perron dimensions are therefore equal, so either inclusion is an algebra isomorphism over $R$. Finally, $n=d_{\C}(R)=|G/H|\in\mathbb N$. Since the action of $G$ on $G/H$ has kernel $\bigcap_{g\in G}gHg^{-1}=1$, the associated homomorphism $G\to S_n$ is injective. Then
\[
d_{\C}(R^{\cl})=|G|\le n!,
\]
proving \eqref{eq:closure-bound}.
\end{proof}

Integrality of $d_{\C}(R)$ is a necessary condition for Galois closure. This integrality condition is weaker than the monodromy condition, which is sensitive to the braiding. 

\subsection{The defect module and relative automorphisms of the closure}
Fix an inclusion $B\into A$ of connected \etal\ algebras in $\C$, and put $\D=\C_B^0$. By \cref{rem:defect-normal}, the defect module $W_A$ vanishes if and only if $A/B$ is Galois. Locality of $W_A$ has a corresponding interpretation for the Galois closure.

\begin{theorem}
\label{thm:defect-module-closure}
The extension $A/B$ admits a Galois closure if and only if $W_A\in\D_A^0$. When this holds, fix a closure $u:A\into L$ in $\D$ and put
\[
G=\Aut_{\alg,\D}(L),\qquad H=\Aut_{\alg,\D}(L\mid A)=\{\sigma\in G\mid \sigma\circ u=u\}.
\]
There are symmetric tensor equivalences
\begin{equation}\label{eq:defect-closure-categories}
\langle A\rangle_{\D}\simeq \Rep\!\left(G\right),\qquad\mathcal T_A:=\langle W_A\rangle_{\D_A^0}\simeq \Rep\!\left(H\right).
\end{equation}
Under the first equivalence, $L$ corresponds to the regular function algebra $\CC^G$. Under the second, $L$, viewed as an algebra over $A$ via $u$, corresponds to the regular function algebra $\CC^H$, and $W_A$ corresponds to a faithful $H$-representation of dimension
$\Delta_{\D}(A)$. In particular, let $R_A$ be the regular function algebra of $\mathcal T_A$. Under \cref{prop:local-transitivity}, $R_A$ corresponds to an algebra $\widetilde R_A$ in $\D$ with structure map $\eta_{R_A}:A\to\widetilde R_A$. There is an algebra isomorphism $\theta:\widetilde R_A\xrightarrow{\sim}L$ in $\D$ satisfying $\theta\circ\eta_{R_A}=u$.
\end{theorem}

\begin{proof}
The unit $A$ of $\D_A$ is local, and $\D_A^0$ is closed under direct sums and summands. Thus $W_A$ is local if and only if $F_A(A)$ is local. By \cref{prop:centralizing-free} applied in $\D$, this holds if and only if $c_{A,A}^2=\id_{A\otimes_B A}$, where $c$ is the braiding of $\D$. By \cref{thm:closure}, this is equivalent to the existence of a Galois closure of $A/B$.

Suppose a closure exists. By \cref{thm:closure}, $\E=\langle A\rangle_{\D}$ is equivalent to $\Rep(G)$, with $L$ corresponding to $\CC^G$ and $u$ to pullback along $G\to G/J$ for a core-free subgroup $J\leq G$. Right translation $R_g$ fixes $\CC^{G/J}$ pointwise if and only if $g\in J$. Thus $J=H$, giving the first equivalence in \eqref{eq:defect-closure-categories}.

An $A$-module in $\E$ is a $G$-equivariant family of vector spaces indexed by $G/H$. Taking the fiber at the coset $H$ gives a symmetric tensor equivalence $\E_A\simeq\Rep(H)$. Under this equivalence, $F_A|_{\E}$ is restriction along $H\hookrightarrow G$ \cite[Remark~3.23]{DMNO13}. Since $\E$ is symmetric, $\E_A$ is a full braided fusion subcategory of $\D_A^0$. In particular, $F_A(A)$ corresponds to $\CC^{G/H}$ restricted to $H$. The $H$-invariant functions in $\CC^{G/H}$ are those constant on each orbit of the left $H$-action on $G/H$. For such an orbit $O$, abbreviate
\[
 \CC^O_0=\left\{f\in\CC^O\ \middle|\ \sum_{x\in O}f(x)=0\right\}.
\]
Splitting the functions on each orbit into constant and zero-sum functions allows us to write
\begin{equation}\label{eq:defect-module-orbits}
 W_A\ \longleftrightarrow\
 \bigoplus_{O\in H\backslash(G/H)}\CC^O_0,\qquad\Delta_{\D}(A)=\sum_{O\in H\backslash(G/H)}(|O|-1).
\end{equation}
The action of $H$ on $G/H$ is faithful because $H$ is core-free in $G$. Since $H$ acts trivially on the constant functions on each orbit, its action on $W_A$ is faithful as well. A faithful representation of a finite group tensor-generates its representation category, proving the second equivalence in \eqref{eq:defect-closure-categories}, with $\langle 0\rangle=\Vec$ when $H=1$.

Finally, the fiber of $G\to G/H$ over the coset $H$ is $H$ with its left regular action. Thus the algebra $L$ over $A$ corresponds to $\CC^H$ under $\E_A\simeq\Rep(H)$. It follows that $R_A$ and $L$ are isomorphic as algebras in $\D_A^0$. An algebra isomorphism between them preserves their units, which in $\D$ says precisely that $\theta\circ\eta_{R_A}=u$ and indeed the choices of $\theta$ form an $H$-torsor under postcomposition.
\end{proof}

\begin{corollary}
\label{cor:defect-closure-exact}
With $u:A\into L$ as in \cref{thm:defect-module-closure}, let $P_{L/A}:\D_A\to\D_L$ be extension of scalars, $P_{L/A}(M)=M\otimes_A L$. Then $P_{L/A}F_A\cong F_L$ as tensor functors, and there are two exact sequences of fusion categories
\[
\langle A\rangle_{\D}\lhook\joinrel\longrightarrow \D\xrightarrow{\ F_L\ } \D_L,\qquad\qquad
\mathcal T_A\lhook\joinrel\longrightarrow \D_A\xrightarrow{\ P_{L/A}\ } \D_L.
\]
Under \eqref{eq:defect-closure-categories}, the functor induced by $F_A$ from the first kernel to the second is $\res^G_H:\Rep(G)\to\Rep(H)$. If $\Delta_{\D}(A)=0$, one may take $L=A$ and $u=\id_A$. The first sequence is then the exact sequence for $F_A$, and $P_{L/A}$ is tensor isomorphic to the identity of $\D_A$.
\end{corollary}

\begin{proof}
Transitivity of extension of scalars gives $P_{L/A}F_A\cong F_L$ \cite[Section~3.6]{DMNO13}. Since $F_L$ is dominant, so is $P_{L/A}$. The right adjoints of $F_L$ and $P_{L/A}$ take the unit of $\D_L$ to $L$ in $\D$ and to $L$ over $A$ in $\D_A$, respectively. By \cref{thm:defect-module-closure}, these are the regular function algebras of $\Rep(G)$ and $\Rep(H)$ under their respective equivalences. Both are self-trivializing, since free modules over $\CC^K$ in $\Rep(K)$ correspond to the underlying vector spaces. By \cite[Proposition~6.7]{BN11}, the two functors are normal and their kernels are generated by their respective induced algebras.
These kernels are therefore $\langle A\rangle_{\D}$ and $\mathcal T_A$. The fiber at $H$ identifies $F_A$ on the kernels with $\res^G_H$.
\end{proof}

\begin{remark}\label{rem:defect-closure-small}
Suppose $A/B$ admits a closure. If $\Delta_{\D}(A)=1$, \eqref{eq:defect-module-orbits} gives one $H$-orbit of size two and all other orbits are singletons. Faithfulness then identifies $H$ with $C_2$, and $W_A$ affords its sign character. In particular, $L\cong A\oplus W_A$ as $A$-modules.

At defect two, even algebras of the same degree can have different relative automorphism groups. Take $A$ to be the function algebra on the natural four-point $G$-set, first in $\Rep(A_4)$ and then in $\Rep(S_4)$. In both cases the point stabilizer has orbits of sizes one and three, so $\Delta(A)=2$. For $G=A_4$ the stabilizer is $C_3$, and $W_A$ is the sum of its two nontrivial characters. For $G=S_4$ the stabilizer is $S_3$, and $W_A$ is its irreducible two-dimensional standard representation.
\end{remark}

\subsection{Prescribing the restriction homomorphism}
Bischoff--Jones--Lu--Penneys construct a realization of any given short exact sequence of finite groups using Drinfeld centers of pointed fusion categories \cite[Section~5.4]{BJLP19}. Here the ambient category $\C$ and the embedding $J:\Rep(G)\to\C$ are prescribed in advance.

\begin{proposition}\label{prop:prescribed}
Fix a fully faithful braided tensor functor $J:\Rep(G)\to\C$ and let $A=J(\CC^G)$ be the regular algebra of the image of $J$. Let $\alpha:K\onto G$ be a finite group epimorphism. There is a Galois algebra $C$ and an inclusion $A\into C$ whose restriction map is $\alpha$ if and only if there is a fully faithful braided tensor functor $L:\Rep(K)\to\C$ and a braided tensor natural isomorphism
\begin{equation}\label{eq:extension-functor}
L\circ\alpha^*\cong J
\end{equation}
where $\alpha^*:\Rep(G)\to\Rep(K)$ is the tensor functor defined by $\alpha^*(V,\rho)=(V,\rho\circ\alpha)$ (inflation along $\alpha$). Such an inclusion satisfies
\[
A=C^{\ker\alpha},\qquad
\langle A\rangle\subset\langle C\rangle.
\]
\end{proposition}

\begin{proof}
Apply the given functor $L$ to the injective function-algebra map $\alpha^*:\CC^G\into\CC^K$, and use \eqref{eq:extension-functor}. Right translation gives restriction exactly $\alpha$, and the functions fixed by $\ker\alpha$ are precisely those constant on its cosets. Conversely, realize $C$ as the regular algebra in $\Rep(K)=\langle C\rangle$. By \cref{prop:correspondence}, the intermediate Galois algebra $A$ is $\CC^{K/N}$ for a normal subgroup $N$. The given restriction map identifies $N=\ker\alpha$ and $K/N=G$. The subcategory $\langle A\rangle$ is the inflation image of $\Rep(G)$ and since restriction agrees with $\alpha$ under the chosen group identifications, using $g\mapsto J(R_g)$ for $G$, Tannakian reconstruction gives $L\circ\alpha^*\cong J$
as braided tensor functors, proving \eqref{eq:extension-functor}.
\end{proof}

In particular, realizable groups over a fixed base are closed under quotients. Subgroups generally require a change of base: for $H\le G$, the realization of $H$ is $A^H\into A$. For example, in $\Rep(A_5)$ the only Galois groups over the unit are $A_5$ and $1$, since fusion subcategories correspond to quotient groups. A subgroup of order two becomes realizable over the corresponding coset algebra.

\section{De-equivariantization and equivariant descent}
\label{sec:descent}
Fix a Galois extension $B\into A$ of connected \etal\ algebras in $\C$, and put $\D=\C_B^0$. Regard $A$ as a Galois algebra in $\D$, and write $Q=\Aut_{\alg,\C}(A\mid B)=\Aut_{\alg,\D}(A)$ and $\E=\langle A\rangle_{\D}\simeq\Rep(Q)$.
\subsection{Equivariantization and de-equivariantization}

The fusion category $\M=\D_A$ of right $A$-modules in $\D$, with tensor product $\otimes_A$ and unit $A$, is called the \emph{de-equivariantization} of $\D$ by $\E$ (or by $A$). Here $\otimes_A$ is formed inside $\D$, whose native tensor product is $\otimes_B$. An element $q\in Q=\Aut_{\alg,\D}(A)$ acts on $\M$ by twisting the module action:
\begin{equation}\label{eq:Q-module action de-equivar}
T_q(M,\mu_M)= \bigl(M,\mu_M(\id_M\otimes_B q^{-1})\bigr).
\end{equation}
Note that $T_e =\id$ for $e$ the identity of $Q$. These functors are tensor autoequivalences. Under $\E\simeq\Rep(Q)$, the automorphism $q$ corresponds
to right translation on the regular function algebra.

Write $\mu_{q,r}:T_qT_r\Rightarrow T_{qr}$ for the coherence isomorphisms of this action, normalized so that $\mu_{e, q} = \mu_{q, e} = \id_{T_q}$. The \emph{equivariantization} $\M^Q$ has objects $(X,\{u_q\}_{q\in Q})$, where $X\in\M$ and $u_q:T_qX\xrightarrow{\sim}X$ are morphisms in $\M$ satisfying
\[
u_e=\id_X, \qquad u_q\circ T_q(u_r) = u_{qr}\circ\mu_{q,r,X}.
\]
A morphism $(X,\{u_q\})\to(Y,\{v_q\})$ is a morphism $f:X\to Y$ in $\M$ satisfying
\[
f\circ u_q=v_q\circ T_q(f) \qquad(q\in Q).
\]
The equivariantization $\M^Q$ admits a tensor product $(X, u)\otimes (Y, v) = (X\otimes_A Y, u\otimes v)$ for $u\otimes v$ defined by the composition of natural isomorphisms
\[
(u\otimes v)_q=T_q(X\otimes_AY)\stackrel{\sim}{\longrightarrow} T_q(X)\otimes_A T_q(Y)\stackrel{\sim}{\longrightarrow} X\otimes_AY
\]
where the first map is tensor structure of $T_q$ and the second is $u_q\otimes_Av_q$. The following result, which follows from \cite[Sections 4.1--4.2, especially Proposition 4.19]{DGNO10} applied to the regular algebra of $\E\simeq\Rep(Q)$, assembles these observations.

\begin{proposition}
\label{prop:de-equivariant-actions}
With the preceding notation, the de-equivariantization $\M=\D_A$ carries a canonical action of $Q$ by tensor
autoequivalences. Its equivariantization $\M^Q$ carries a canonical action of the tensor category $\Rep(Q)$,
induced by a fully faithful tensor functor
\[
\iota_Q:\Rep(Q)\longrightarrow\M^Q.
\]
\end{proposition}

\begin{proof}
The action of $Q$ on $\M=\D_A$ is given by (\ref{eq:Q-module action de-equivar}). For $(V,\rho)\in\Rep(Q)$ and $(X,u)\in\M^Q$, define
\[
(V,\rho)\triangleright(X,u) = \bigl(V\odot X,\{\rho(q)\odot u_q\}_{q\in Q}\bigr).
\]
Here $\odot$ denotes tensoring by a finite-dimensional vector space, and we use the canonical identification
$T_q(V\odot X)\cong V\odot T_qX$. On morphisms the action is $(a,f)\mapsto a\odot f$. The corresponding tensor embedding is
\[
(V,\rho)\mapsto\bigl(V\odot A,\{\rho(q)\odot q\}_{q\in Q}\bigr).
\]
For the tensor structures, coherence, and full faithfulness, see \cite[Sections 4.1--4.2]{DGNO10}, especially Sections 4.1.3--4.1.4 for the two actions.
\end{proof}

\begin{proposition}
\label{prop:equivariant-reconstruction}
Let $V:\M^Q\to\M$ be the functor forgetting the equivariant structures. Then the assignment
\[
\Theta(Y)= \bigl(Y\otimes_B A,\{\id_Y\otimes_B q\}_{q\in Q}\bigr), \qquad \Theta(f)=f\otimes_B\id_A,
\]
defines a tensor equivalence
\[
\Theta:\D\xrightarrow{\sim}\M^Q.
\]
Moreover, $V\circ\Theta\cong F_A$ as tensor functors, where $F_A:\D\to\D_A$ is the free-module functor of (\ref{eq:free}).
\end{proposition}
For comparison, under the trivial action of $Q$ on $\Vec$, an equivariant structure on a vector space $V$ consists of linear automorphisms satisfying $u_qu_r=u_{qr}$, and $\Vec^Q\simeq\Rep(Q)$.

\begin{remark}
In the notation of \cref{cor:defect-closure-exact}, the description
of $F_A$ as restriction extends from the kernels to the entire
categories. Indeed, applying \cref{prop:equivariant-reconstruction}
to $L$ identifies $\D$ with $(\D_L)^G$ and $A=L^H$ with the coset
algebra $\CC^{G/H}\odot\one_{\D_L}$. Taking the summand at the
identity coset $H$ identifies $\D_A$ with $(\D_L)^H$ by
\[
M\longmapsto
\bigl(M\otimes_A L,\{\id_M\otimes_A h\}_{h\in H}\bigr).
\]
For $M=F_A(X)$, the canonical isomorphism
$(X\otimes_B A)\otimes_A L\cong X\otimes_B L$ identifies these
maps with $\id_X\otimes_B h$ for $h\in H$. Thus the factorization
$P_{L/A}F_A\cong F_L$ takes the form
\[
(\D_L)^G \xrightarrow{\ \res^G_H\ } (\D_L)^H
         \xrightarrow{\ U_H\ } \D_L,
\qquad U_H\circ\res^G_H=U_G.
\]
The two exact sequences of \cref{cor:defect-closure-exact} are
therefore the equivariantization sequences of
\cite[Corollary~5.22]{BN11} for the actions of $G$ and $H$ on $\D_L$.\end{remark}

\subsection{Crossed de-equivariantization}\label{sec:crossed-deequivariantization}
It will turn out that the neutral component of $\M=\D_A$ contains the Tannakian subcategories used to study restriction and Galois closure. The full grading and the crossed braiding on $\M$ will determine the local modules over intermediate algebras in \cref{thm:intermediate-category}. $\M$ has a $Q$-grading
\begin{equation}\label{eq:crossed}
\M=\bigoplus_{q\in Q}\M_q
\end{equation}
where $\M_q$ consists of those objects $(M,\mu_M)\in\D_A$ satisfying
\begin{equation}\label{eq:M_q pentagon}
\mu_Mc_{A,M}c_{M,A}=\mu_M(\id_M\otimes_B q):M\otimes_B A\longrightarrow M,
\end{equation}
where $q\in Q=\Aut_{\alg,\D}(A)$ corresponds to right translation on $\CC^Q$ under the equivalence $\E\simeq\Rep(Q)$. The action satisfies $T_q(\M_r)=\M_{qrq^{-1}}$. With our convention for right modules and $\otimes_A$, we use right crossed braidings
\[
c^r_{X,Y}:X\otimes_A Y\xrightarrow{\sim} Y\otimes_A T_{r^{-1}}X, \qquad Y\in\M_r.
\]
These descend from the braiding of $\D$. For equivariant objects $(X,u)$ and $(Y,v)$, the induced braiding on $X\otimes_A Y_r$ is
\[
(\id_{Y_r}\otimes_Au_{r^{-1}})\circ c^r_{X,Y_r}.
\]The pentagon (\ref{eq:M_q pentagon}) reduces to (\ref{eq:locality}) when $q = e$, so  $\M_e=\D_A^0$, the subcategory of local $A$-modules in $\D$. Each $T_q$ preserves $\M_e$ and restricts to a braided tensor autoequivalence thereof. We have
\begin{equation}\label{eq:equivariantization}
\D\simeq\M^Q,\qquad C_{\D}(\E)\simeq(\M_e)^Q.
\end{equation}
where recall $C_{\D}(\E)$ is the centralizer of $\E$ in $\D$ and $\M^Q$ is equivariantization as in the previous subsection. These crossed de-equivariantization results are \cite[Theorem 4.44 and Proposition 4.56]{DGNO10}. The $Q$-grading need not be faithful when $\D$ is degenerate. 

By \eqref{eq:equivariantization}, the free $A$-module functor is the forgetful functor $\M^Q\to\M$ whose right adjoint $I$ (induction) has underlying object
\begin{equation}\label{eq:induction}
I(R)=\bigoplus_{q\in Q}T_qR.
\end{equation}
For an algebra $R$, the product in \eqref{eq:induction} is componentwise, so this is also a finite product of algebras. The equivariant structure translates summands by left multiplication in $Q$.

Now let $\F\subset\M_e$ be Tannakian with regular algebra $R$ and group $N=\Aut_{\alg,\M_e}(R)$. By the algebra-over-$A$ correspondence, $R$ determines a connected \etal\ algebra $C$ in $\D$ and a Galois extension $A\into C$ with group $N$. Under \eqref{eq:equivariantization}, $C$ is $I(R)$ with its componentwise algebra structure. Indeed, the underlying-object functor $\D_A\to\D$ is right adjoint to $F_A$. Write $U_A:\D_A\to\D$ for the forgetful functor. The lax tensor structure of $U_A$ is given by the canonical quotient
\[
U_A(M_1)\otimes U_A(M_2)
\longrightarrow U_A(M_1\otimes_A M_2).
\]
For $M_1=M_2=R$, composing this quotient with
$U_A(m_R)$ gives the multiplication of $C=U_A(R)$.


\subsection{Restriction}
Continue the notation and setup from the previous paragraph, and write 
\[
S=\Stab_Q(\F)=\{q\in Q:T_q(\F)=\F\}.
\]
For a $Q$-stable algebra $R$, Bischoff--Jones--Lu--Penneys describe the automorphisms of the induced algebra $I(R)$ and the fibers of the projection to $Q$ \cite[Lemma~3.5 and Theorem~3.6]{BJLP19}. In our tower $C=I(R)$, this projection is restriction to $A$. Since $R$ is
the regular algebra of $\F$, the image of restriction is $S$.

\begin{theorem}\label{thm:restriction}
Let $i:A\into C$ be the structure map of $C$ as an algebra over $A$. Then every $\varphi\in\Aut_{\alg,\D}(C)$ preserves $i(A)$, and its restriction $\res_A(\varphi)$ is the unique $q\in Q$ satisfying $\varphi\circ i=i\circ q$. We have an exact sequence
\begin{equation}\label{eq:stabilizer-exact}
1\longrightarrow N\longrightarrow\Aut_{\alg,\D}(C)
\xrightarrow{\ \res_A\ } S\longrightarrow 1.
\end{equation} Moreover,
\begin{equation}\label{eq:closure-of-base}
C^{\Aut_{\alg,\D}(C)}=A^S,\qquad|\Aut_{\alg,\D}(C)|=|N||S|.
\end{equation}
The composite $\one\into C$ is Galois if and only if $S=Q$.
\end{theorem}
\begin{proof}
Forget the equivariant structure and write $C=\prod_{x\in Q}T_xR$ in $\M$. Since each $T_xR$ is connected, $\Hom_\M(\one, T_xR) = \CC$ and therefore
\[
\Hom_{\M}(\one,C)\cong\CC^Q.
\]
The primitive idempotents of $\Hom_{\M}(\one,C)$ are the maps $e_x:\one_{\M}\to C$ whose component in $T_xR$ is the unit map of $T_xR$ and whose components in all other factors are zero. The maximal trivial subobject of $C$ is the direct sum of these units, which is the underlying algebra of $A$ and which is preserved by every algebra automorphism. For any algebra automorphism $\varphi$ of $C$ in $\D$, the composite
\[
A\into C\xrightarrow{\varphi}C\rightarrow C/A
\]
vanishes after applying the faithful exact forgetful functor $\D\simeq\M^Q\to\M$ and therefore vanishes in $\D$. Applying the same argument to the inverse proves preservation as a subalgebra.

An equivariant automorphism permutes the factors compatibly with the left regular $Q$-action. The induced permutation is therefore right translation. An automorphism restricting to $q\in Q=\Aut(A)$ exists precisely when $T_qR$ is algebra-isomorphic to $R$. One can see sufficiency by choosing such an isomorphism on the identity factor and transporting it equivariantly to every factor. Necessity follows by restricting an automorphism to that factor. The right-translation convention identifies the quotient with $q$ rather than $q^{-1}$, just as $R_qf(x)=f(xq)$ acts on functions.

Since regular algebras generate their Tannakian subcategories and are unique up to algebra isomorphism within them,
\[
T_qR\cong R\text{ as algebras}\quad\Longleftrightarrow\quad T_q\F=\F.
\]
An automorphism inducing the identity permutation is determined uniquely by its restriction to the identity factor. This identifies the kernel with $N$ and proves \eqref{eq:stabilizer-exact}.

The kernel $N=\Aut(C\mid A)$ has fixed algebra $A$, because $A\into C$ is Galois. Taking fixed algebras in stages gives $C^{\Aut(C)}=A^S$. The order formula follows from exactness.

If $C$ is Galois, \cref{prop:correspondence} applied to its intermediate Galois algebra $A$ makes restriction surjective, so $S=Q$. Conversely assume $S=Q$. The subcategory $\F$ is stable, and its equivariantization $\F^Q$ is a full symmetric fusion subcategory of $\D$. Composing the faithful symmetric forgetful functor $\F^Q\to\F$ with a symmetric fiber functor on $\F$ gives a symmetric fiber functor on $\F^Q$. Thus $\F^Q$ is Tannakian, as also follows from \cite[Corollary 4.31]{DGNO10}.

The algebra $C=I(R)$ belongs to $\F^Q$, is connected, and has dimension $|Q||N|=\FPdim(\F^Q)$. In a Tannakian category, a connected \etal\ algebra of dimension equal to the category dimension is regular. Thus $C$ is Galois.
\end{proof}

\begin{remark}\label{rem:extension-pairs}
The extension \eqref{eq:stabilizer-exact} can be written without choosing lifts in $\Aut(C)$. The fiber of $\res_A$ over $q\in S$ is identified with the set of algebra isomorphisms $\varphi:T_qR\to R$. Identifying $q\in Q$ with the automorphism
$(R_qf)(x)=f(xq)$ of $\CC^Q$, composition in $\Aut_{\alg,\D}(C)$ is given by
\begin{equation}\label{eq:pair-product}
(q,\varphi)(r,\psi)
=\bigl(qr,\varphi\circ T_q(\psi)\circ\mu_{q,r,R}^{-1}\bigr).
\end{equation}
Associativity of \eqref{eq:pair-product} is coherence for the action. To check the group convention, note that when the $Q$-action is strict (i.e. $\mu_{q, r} = \id$), $(q,\varphi)$ sends the factor $T_xR$ to $T_{xq^{-1}}R$ by $T_{xq^{-1}}(\varphi)$ and composition gives \eqref{eq:pair-product}. This realizes the extension group concretely. We revisit this in \cref{prop:splitting}.
\end{remark}

\subsection{A numerical formula for failure of transitivity}
\begin{theorem}\label{thm:defect}
With the same notation,
\begin{align}
d_{\D}(C)&=|Q||N|,\label{eq:dimension-composite}\\
\dim\End_{\D}(C)&=\sum_{q\in Q}\FPdim(\F\cap T_q\F).\label{eq:end-intersection}
\end{align}
The nonnegative defect $\Delta(C)=d_{\D}(C)-\dim\End_{\D}(C)$ is given by \eqref{eq:intro-defect} and vanishes if and only if $\F$ is $Q$-stable. We have
\begin{equation}\label{eq:defect-lower}
\Delta(C)\ge\frac{|N|}{2}(|Q|-|S|).
\end{equation}
If $\F\cap T_q\F=\Vec$ whenever $q\notin S$, then
\[
\Delta(C)=(|Q|-|S|)(|N|-1).
\]
\end{theorem}
\begin{proof}
The forgetful tensor functor $\M^Q\to\M$ preserves Frobenius--Perron dimension so \eqref{eq:induction} implies \eqref{eq:dimension-composite}. Use adjoints to write
\[
\End_{\D}(I(R))\cong \Hom_{\M}\left(\bigoplus_{q\in Q}T_qR,R\right)
\]
as vector spaces. Both $R$ and $T_qR$ lie in $\M_e$, which is full in $\M$. The regular object of Tannakian subcategory $\F$ is defined to be
\[
R\cong\bigoplus_{X\in\Irr(\F)}d(X)X
\]
with dimensions agreeing with those computed in $\M_e$. 
The simple objects common to $\F$ and $T_q\F$ are those appearing in their intersection. Semisimplicity gives
\[
\dim\Hom_{\M}(T_qR,R)=\sum_{X\in\Irr(\F\cap T_q\F)}d(X)^2=\FPdim(\F\cap T_q\F),
\]
from which we infer \eqref{eq:end-intersection}.

Each intersection is a Tannakian subcategory of $\F\simeq\Rep(N)$, and hence corresponds to a quotient of $N$, and thus $\FPdim(\F\cap T_q\F)\le |N|$ with equality iff $T_q\F=\F$. A proper intersection has dimension at most $|N|/2$. Summing these bounds proves \eqref{eq:defect-lower}, and substituting $\FPdim(\F\cap T_q\F)=1$ for $q\notin S$ gives $\Delta(C)=(|Q|-|S|)(|N|-1)$.
\end{proof}

\begin{example}\label{ex:A4}
Take $\D=\Rep(A_4)$, let $K\cong C_2\times C_2$ be the normal Klein four subgroup, and let $H$ be one of its three subgroups of order two. Set
\[
A=\CC^{A_4/K},\qquad C=\CC^{A_4/H}.
\]
The extensions $\CC\into A$ and $A\into C$ are Galois with groups $Q=A_4/K\cong C_3$ and $N=K/H\cong C_2$. The de-equivariantization is $\Rep(K)$, and $Q$ cyclically permutes the three subcategories $\Rep(K/H)$ corresponding to the three isomorphic choices of $H$. Thus $S=1$ and
\[
\Aut_{\alg,\D}(C)\cong C_2,\qquad
d_{\D}(C)=6,\qquad \dim\End_{\D}(C)=2+1+1=4.
\]
In particular $\Delta(C)=2$, and $C^{\Aut(C)}=A\ne\CC$. This computes both the restriction obstruction and the numerical defect.
\end{example}

\subsection{Splitting and coherent lifts}
\begin{proposition}\label{prop:splitting}
The extension \eqref{eq:stabilizer-exact} splits if and only if $R$ admits an $S$-equivariant algebra structure for the restricted action. When $N$ is abelian, choose algebra isomorphisms $\varphi_q:T_qR\to R$ for $q\in S$, with $\varphi_e=\id_R$ when $e$ is the identity of $S$. Define
\begin{align}
a_q(n)&=\varphi_q\,T_q(n)\,\varphi_q^{-1},\label{eq:kernel-action}\\
c(q,r)&=\varphi_q\,T_q(\varphi_r)\,\mu_{q,r,R}^{-1}\,\varphi_{qr}^{-1}\in N.
\label{eq:cocycle}
\end{align}
Then $a$ is an action of $S$ on $N$, $c$ is a normalized $2$-cocycle, and the extension splits if and only if $[c]=0$ in $H^2(S,N)$.
\end{proposition}

\begin{proof}
The splitting criterion follows from \cite[Theorem~3.7]{BJLP19} for the restricted $S$-action on $R$. For the normalized set-theoretic section $s(q)=(q,\varphi_q)$, \eqref{eq:pair-product} gives
\[
a_q(n)=s(q)ns(q)^{-1},\qquad c(q,r)=s(q)s(r)s(qr)^{-1}.
\]
When $N$ is abelian, these are the induced $S$-action on $N$ and the normalized cocycle representing the extension. Thus the extension splits precisely when $[c]=0$ in $H^2(S,N)$.
\end{proof}

When $S=Q$, \cref{thm:restriction} gives a Galois composite. If $N$ is abelian, the class $[c]$ vanishes precisely when the lifts of elements of $Q$ can be chosen multiplicatively.

\section{Composita and the braiding obstruction}
\label{sec:composita}

\subsection{Realizations over the same base}
A \emph{Galois enlargement} of an algebra $R\in\D$ is a Galois algebra $A\in\D$ with $R\into A$ as a subalgebra. A \emph{common Galois enlargement} of $A_1,A_2\in\D$ is a Galois algebra $A\in\D$ with algebra inclusions $A_i\into A$ for $i=1,2$.

\begin{theorem}\label{thm:compositum}
Let $A_1,A_2$ be Galois algebras in $\D$, with groups $G_1,G_2$ and Tannakian subcategories $\E_1,\E_2$. The following conditions are equivalent:
\begin{enumerate}
\item there is a common Galois enlargement of the algebras $A_1$ and $A_2$;
\item $\E_1$ and $\E_2$ centralize one another;
\item the fusion subcategory $\E_1\vee\E_2$ they generate is Tannakian.
\end{enumerate}
When these conditions hold, write $\E_1\cap\E_2\simeq\Rep(Q)$. After compatible choices of fiber functors, there are epimorphisms $G_i\onto Q$, and
\begin{equation}\label{eq:goursat}
\E_1\vee\E_2\simeq\Rep(G_1\times_QG_2).
\end{equation}
The regular algebra $A$ of this join is a least common Galois enlargement up to isomorphism, with
\begin{equation}\label{eq:compositum-degree}
d_{\D}(A)=\frac{|G_1||G_2|}{|Q|}.
\end{equation}
The commutative algebra $A_1\otimes A_2$ is a product of $|Q|$ connected algebras, each isomorphic to $A$. In particular $A_1\otimes A_2$ is connected if and only if $\E_1\cap\E_2=\Vec$.
\end{theorem}

\begin{proof}
A common Galois enlargement generates a symmetric subcategory containing $\E_1$ and $\E_2$, i.e. (i)$\Rightarrow$(ii). If they centralize one another, their join is symmetric, and furthermore Tannakian since parity in a super fiber functor is trivial on each Tannakian subcategory and therefore on the category they generate, so also (ii)$\Rightarrow$(iii). The regular algebra of the join contains the regular algebras of both subcategories by pullback along the corresponding quotient maps, completing one cycle of implications with (iii)$\Rightarrow$(i).

Choose a symmetric fiber functor $\omega$ on the join and let $G$ be the group of tensor automorphisms of $\omega$. The inclusions $\E_i\subset\Rep(G)$ give epimorphisms $p_i:G\onto G_i$, the combined map into $G_1\times G_2$ is injective, and its kernel acts trivially on both subcategories hence on all of $\Rep(G)$. Thus $G$ can be written as a subdirect product. Put $K_i=\ker p_i$. Representations lying in both subcategories are trivial on $K_1K_2$, and we conclude
\[
Q=G/(K_1K_2).
\]
The natural homomorphism $G\to G_1\times_QG_2$ is injective, and it is surjective for the following reasons. 
For a compatible pair $(xK_1,yK_2)$, equality of the images of $xK_1$ and $yK_2$ in $Q=G/(K_1K_2)$ gives $y=xk_1k_2$ with $k_i\in K_i$. Then $z=xk_1=yk_2^{-1}$ satisfies $zK_1=xK_1$ and $zK_2=yK_2$, proving surjectivity and hence \eqref{eq:goursat}. For \eqref{eq:compositum-degree}, note that each $g_1\in G_1$ has $|G_2|/|Q|$ compatible choices of $g_2\in G_2$.

In $\Rep(G)$ the algebra $A_1\otimes A_2$ is the function algebra on $G_1\times G_2$ with diagonal $G$-action through $p_1,p_2$. The action is free, because a stabilizer is conjugate to $\ker p_1\cap\ker p_2=1$, and hence has $|G_1||G_2|/|G|=|Q|$ orbits, all regular. Taking function algebras proves the product decomposition. Projection onto any orbit algebra is injective on each factor $A_i$, since both coordinate projections of an orbit are surjective. Finally, any common Galois enlargement contains the join as a Tannakian subcategory, and hence contains a regular algebra of that join. Thus every common Galois enlargement of $A_1$ and $A_2$
contains a subalgebra isomorphic to $A$ and the proof is complete.
\end{proof}

\begin{remark}
Any connected factor of $A_1\otimes A_2$ may serve as the common Galois enlargement $A$. The quotient maps and identifications in \eqref{eq:goursat} depend on compatible choices of fiber functors. The isomorphism classes of $G$ and $A$ are independent of these choices.
\end{remark}

\begin{example}\label{ex:toric}
Let $\D$ be the pointed non-degenerate braided fusion category with simple objects $1,e,m,em$ forming the group $K=\{1,e,m,em\}\cong C_2\times C_2$, so in particular each non-trivial simple object satisfies $x\otimes x\simeq 1$. Assume a quadratic form $q:K\to\CC^\times$ given by
\[
q(e)=q(m)=1,\qquad q(em)=-1.
\]
By the classification of pointed braided fusion categories, the pair $(K,q)$ determines $\D$ up to braided tensor equivalence \cite[Theorem~8.4.12]{EGNO15}, and the double braiding is given by
\begin{equation}\label{eq:double brade example}
c_{y,x}\circ c_{x,y} = \frac{q(xy)}{q(x)q(y)}\,\id_{x\otimes y}
\end{equation}
for simple objects $x,y$. The subcategories generated by $e$ and by $m$ are each $\Rep(C_2)$, and $1\oplus e$ and $1\oplus m$, the regular objects of the fusion subcategories $\langle e\rangle$ and $\langle m\rangle$, are Galois algebras. On the other hand, equation (\ref{eq:double brade example}) becomes $c_{m, e}\circ c_{e, m} = -\id_{e\otimes m}$ and thus $\langle e\rangle$ and $\langle m\rangle$ do not centralize one another. By \cref{thm:compositum} then, the algebras $1\oplus e$ and $1\oplus m$ admit no common Galois enlargement in $\D$.
\end{example}

\begin{proposition}\label{prop:external}
If $A_i$ is connected \etal\ in $\D_i$, then
\[
\Delta(A_1\boxtimes A_2) =\Delta(A_1)d_{\D_2}(A_2)+\dim\End_{\D_1}(A_1)\Delta(A_2).
\]
Thus $A_1\boxtimes A_2$ is Galois if and only if both $A_i$ are Galois. In that case $A_1\boxtimes A_2$ has group $G_1\times G_2$ and generates the Tannakian subcategory $\E_1\boxtimes\E_2$.
\end{proposition}

\begin{proof}
Put $\D=\D_1\boxtimes\D_2$ and $A=A_1\boxtimes A_2$. The componentwise algebra structure on $A$ is commutative. If $s_i:A_i\to A_i\otimes A_i$ is a bimodule section of multiplication, then $s_1\boxtimes s_2$ is a bimodule section of multiplication on $A$, thus $A$ is separable. Moreover, the Hom-space formula for the Deligne product gives
\[
\Hom_{\D}(\one_{\D},A)\cong\Hom_{\D_1}(\one_{\D_1},A_1)\otimes_{\CC}\Hom_{\D_2}(\one_{\D_2},A_2)\cong\CC
\]
and hence $A$ is connected \etal. Write
\[
d_i=d_{\D_i}(A_i),\qquad e_i=\dim_{\CC}\End_{\D_i}(A_i),\qquad\delta_i=\Delta_{\D_i}(A_i)=d_i-e_i.
\]
The simple objects of $\D$ are the external products $X\boxtimes Y$ of simple objects in the two factors. The assignment $X\boxtimes Y\mapsto d_{\D_1}(X)d_{\D_2}(Y)$ extends to a positive unital ring homomorphism on the Grothendieck ring, which by uniqueness of Frobenius--Perron dimension gives $d_{\D}(A)=d_1d_2$. Also,
\[
\End_{\D}(A)
\cong
\End_{\D_1}(A_1)\otimes_{\CC}\End_{\D_2}(A_2),
\]
so $\dim_{\CC}\End_{\D}(A)=e_1e_2$ and consequently,
\begin{align*}
\Delta_{\D}(A)=d_1d_2-e_1e_2&=(d_1-e_1)d_2+e_1(d_2-e_2)\\
&=\Delta_{\D_1}(A_1)d_{\D_2}(A_2)+\dim_{\CC}\End_{\D_1}(A_1)\Delta_{\D_2}(A_2).
\end{align*}
By Lemma~3.1, $\delta_1,\delta_2\ge0$, and since $d_2>0$ and $e_1\ge1$ the identity $\Delta_{\D}(A)=\delta_1d_2+e_1\delta_2$ implies
\[
\Delta_{\D}(A)=0\quad\Longleftrightarrow\quad\delta_1=\delta_2=0.
\]
\cref{thm:recognition} therefore shows that $A$ is Galois if and only if both $A_i$ are Galois.

Suppose now that both $A_i$ are Galois, and write $\E_i=\langle A_i\rangle_{\D_i}\simeq\Rep(G_i)$. Since each $A_i$ contains the tensor unit as a direct summand, both $A_1\boxtimes\one_{\D_2}$ and $\one_{\D_1}\boxtimes A_2$ are direct summands of $A$. These objects generate $\E_1\boxtimes\E_2$, while
$A$ itself belongs to that subcategory, hence $\langle A\rangle_{\D}=\E_1\boxtimes\E_2$. Under the symmetric equivalence
\[
\E_1\boxtimes\E_2
\simeq\Rep(G_1)\boxtimes\Rep(G_2)
\simeq\Rep(G_1\times G_2),
\]
the algebra $A$ corresponds to
\[
\CC^{G_1}\boxtimes\CC^{G_2}
\cong\CC^{G_1\times G_2},
\]
with pointwise multiplication and left translation. Thus $A$ is the regular algebra of $\E_1\boxtimes\E_2$, and \cref{thm:recognition} identifies the algebra automorphism group of $A$ with $G_1\times G_2$.
\end{proof}

\subsection{Closure of extension}
Recall the setup of \cref{sec:descent}: A Galois extension $B\into A$ in $\C$, with
\[
\D=\C_B^0,\qquad Q=\Aut_{\alg,\D}(A),\qquad \M=\D_A.
\]
Let $\F\subseteq\M_e=\D_A^0$ be Tannakian, with $\F\simeq\Rep(N)$ and regular algebra $R$. The algebra-over-$A$ correspondence associates to $R$ a connected \etal\ algebra $C\in\D$ and a Galois extension $A\into C$ with group $N$. The next result decides when $C$ admits a Galois closure in $\D$.

\begin{theorem}\label{thm:orbit-closure}
Abbreviate
\[
\F^{\mathrm{orb}}=\bigvee_{q\in Q}T_q\F\subset\M_e.
\]
The algebra $C$ admits a Galois closure in $\D$ if and only if the subcategories $T_q\F$ pairwise centralize one another, or equivalently if and only if $\F^{\mathrm{orb}}$ is Tannakian. If these conditions hold, write
\[
\F^{\mathrm{orb}}\simeq\Rep(N_{\mathrm{orb}}).
\]
Then the Galois closure of $C$ has group $K$ fitting into a short exact sequence
\begin{equation}\label{eq:orbit-extension}
1\longrightarrow N_{\mathrm{orb}}\longrightarrow K\longrightarrow Q\longrightarrow1.
\end{equation}
If $t=[Q:S]$ is the number of distinct translates of $\F$, the group $N_{\mathrm{orb}}$ is a subdirect product of $t$ copies of $N$, and in particular
\begin{equation}\label{eq:orbit-bound}
d_{\D}(C^{\cl})=|Q||N_{\mathrm{orb}}|\le |Q||N|^t.
\end{equation}
\end{theorem}

\begin{proof}
A join of Tannakian subcategories is Tannakian exactly when its constituent subcategories pairwise centralize, by the argument of \cref{thm:compositum}. The orbit join $\F^{\mathrm{orb}}$ is $Q$-stable. If this join is Tannakian, its equivariantization
\[
\mathcal H=(\F^{\mathrm{orb}})^Q\subset(\M_e)^Q\subset\D
\]
is also Tannakian and contains $C=I(R)$, thus \cref{thm:closure} gives a Galois closure.

In fact $\mathcal H=\langle C\rangle$. The inclusion $A\into C$ puts $\Rep(Q)$ in $\langle C\rangle$. De-equivariantizing a fusion subcategory containing $\Rep(Q)$ gives the $Q$-stable fusion subcategory generated by the forgetful image of the original subcategory. Equivariantization recovers the original subcategory. This follows directly by taking summands of induced objects, or from \cite[Proposition 4.30]{DGNO10}. Here the image of $C$ is $\bigoplus_qT_qR$, whose constituents generate exactly $\F^{\mathrm{orb}}$. Thus $\langle C\rangle_{\D}=(\F^{\mathrm{orb}})^Q=\mathcal H$ and by \cref{thm:closure}, $C^{\cl}$ is the regular
algebra of $\mathcal H$ so the Galois group of $C^{\cl}$ is the Tannaka group of $\mathcal H$.

Conversely, if $C$ admits a Galois closure, then $\langle C\rangle_{\D}$ is Tannakian by \cref{thm:closure}. Since $A\into C$, we have $\Rep(Q)\simeq\langle A\rangle_{\D}\subseteq\langle C\rangle_{\D}$. Every object of $\langle C\rangle_{\D}$ centralizes every object of $\Rep(Q)$, since $\langle C\rangle_{\D}$ is symmetric. The de-equivariantization of $\langle C\rangle_{\D}$ is Tannakian by \cite[Corollary 4.31]{DGNO10} and contains all $T_q\F$. These translates therefore centralize one another.

The inclusion $\Rep(Q)\subset\mathcal H\simeq\Rep(K)$ gives $K\onto Q$. De-equivariantization by this inclusion identifies $\Rep(\ker(K\to Q))$ with $\F^{\mathrm{orb}}$, proving \eqref{eq:orbit-extension}. Each of the $t$ distinct subcategories $T_q\F$ gives a quotient of $N_{\mathrm{orb}}$ isomorphic to $N$. Their combined map is injective, since these subcategories generate $\F^{\mathrm{orb}}$, and surjectivity in each coordinate gives the subdirect-product claim and the bound.
\end{proof}

In \cref{ex:A4}, the three translates generate $\Rep(K)$ for $K=C_2\times C_2$. Thus pullback along $A_4\to A_4/H$ gives the Galois closure $C=\CC^{A_4/H}\into\CC^{A_4}$ of $C$ over $\CC$, and \eqref{eq:orbit-extension} becomes $1\to K\to A_4\to C_3\to1$.

For comparison, consider \cite[Example~5.11]{BJLP19}. Put $\mathcal P=\mathcal Z(\Vec_{C_3})$, $Q=C_2=\langle s\rangle$, and $\D=\mathcal P^Q$. In the coordinates of that example the simple objects of $\mathcal P$ are indexed by $C_3^2$, and $s(x,y)=(-x,y)$. Let $R$ be the regular algebra of the Tannakian subcategory $\F$ supported on $L_-=\{(x,-x):x\in C_3\}$. The tower in $\D$ is $\one\into I(\one)\into C=I(R)$. The translate $T_s\F$ is supported on $L_+=\{(x,x):x\in C_3\}$. Since $L_-\cap L_+=\{0\}$, \cref{thm:defect} gives
\[
d_{\D}(C)=6,\qquad \dim_{\CC}\End_{\D}(C)=3+1=4,\qquad\Delta_{\D}(C)=2.
\]
These are the same values appearing in \cref{ex:A4}. The subgroups $L_-$ and $L_+$ generate $C_3^2$, so we have $\F\vee T_s\F=\mathcal P$. This join is nondegenerate of dimension nine and hence is not symmetric. By \cref{thm:orbit-closure}, $C$ admits no Galois closure in $\D$.

The two degree-six algebras therefore have defect modules of the same dimension, but only one of these modules is local. In \cref{ex:A4}, the left action of $H\cong C_2$ on $A_4/H$ has
two fixed cosets, namely those in $N_{A_4}(H)/H$, and two orbits of size two. By \eqref{eq:defect-module-orbits}, $W_C$ corresponds to the direct sum of two copies of the sign representation of $H$. In the example of \cite[Example~5.11]{BJLP19}, the absence of a
Galois closure implies $W_C\notin\D_C^0$ by \cref{thm:defect-module-closure}.

\section{Intermediate bases and categorical towers}
\label{sec:towers}
\subsection{Local categories over a fixed algebra}
\begin{theorem}\label{thm:intermediate-category}
Let $A$ be Galois in $\D$ with group $G$, and let $\M=\D_A=\bigoplus_{g\in G}\M_g$ be the crossed de-equivariantization of $\D$ by $\langle A\rangle$. For $H\le G$ put $E_H=A^H$ and $\M_H=\bigoplus_{h\in H}\M_h$. Then
\begin{equation}\label{eq:intermediate-local}
\D_{E_H}^0\simeq(\M_H)^H
\end{equation}
as braided fusion categories. Under this equivalence, $E_H\into A$ is the canonical regular $H$-algebra. Taking $H=1$ in \eqref{eq:intermediate-local} gives $\D_A^0=\M_e$, and taking $H=G$ gives $\D\simeq\M^G$.
\end{theorem}

\begin{proof}
Use $\D\simeq\M^G$. The algebra $E_H$ becomes $\CC^{G/H}\otimes\one$ with the usual permutation equivariance. After forgetting $G$-equivariance, an $E_H$-module $X$ decomposes in $\M$ along the primitive idempotents of $\CC^{G/H}$ as
\[
X=\bigoplus_{xH\in G/H}X_{xH}
\]
and $G$-equivariance identifies $T_gX_{xH}$ with $X_{gxH}$. Thus the $E_H$-module $X$ in $\M^G$ is determined up to isomorphism by its identity-coset summand $Y=X_H$ with its induced $H$-equivariant structure. Conversely, induction over the cosets reconstructs $X$ from $Y$. These constructions give inverse equivalences of linear categories between all $E_H$-modules and $\M^H$. Next we identify the tensor structure after imposing locality.

On a homogeneous summand of degree $g$, the double braiding with $E_H$ acts on the coset idempotents by
\[
\delta_{xH}\longmapsto\delta_{g^{-1}xH}
\]
by the right crossed braiding convention of \cref{sec:crossed-deequivariantization}. Hence locality on each nonzero degree-$g$ summand of $X_{xH}$ is equivalent to
\[
g^{-1}xH=xH \quad\Longleftrightarrow\quad g\in xHx^{-1}.
\]
This agrees with $X_{xH}\cong T_x(X_H)$, since $T_x(\M_H)=\bigoplus_{h\in H}\M_{xhx^{-1}}$. Hence locality is the condition $Y\in\M_H$. For local $E_H$-modules $X,X'$ we have
\[
(X\otimes_{E_H}X')_H\cong X_H\otimes_A X'_H, \qquad (E_H)_H\cong A.
\]
Writing $u_h:T_h(X_H)\to X_H$, the induced braiding on a degree-$h$ summand of the second object is
\[
X_H\otimes_A(X'_H)_h \xrightarrow{\,c^h\,} (X'_H)_h\otimes_A T_{h^{-1}}(X_H) \xrightarrow{\,\id\otimes_Au_{h^{-1}}\,} (X'_H)_h\otimes_A X_H.
\]
Thus $X\mapsto X_H$ is a braided tensor equivalence, proving \eqref{eq:intermediate-local}. Finally, $A_H\cong\CC^H\odot\one_{\M}$ with pointwise multiplication and the left-translation action of $H$ and thus $E_H\into A$ corresponds to the regular $H$-algebra.
\end{proof}


\subsection{Tower bounds on dimension}

\begin{corollary}\label{cor:tower-bound}
Let $\D$ be a braided fusion category and suppose we have a proper nesting of connected \etal\ algebras
\[
\one=A_0\subsetneq A_1\subsetneq\cdots\subsetneq A_r
\]
such that every successive extension is Galois. Put $G_i=\Gal(A_i/A_{i-1}) =\Aut_{\mathrm{alg},\mathcal D}(A_i\mid A_{i-1})$. Then
\begin{equation}\label{eq:product-degrees}
d_{\D}(A_r)=\prod_{i=1}^r|G_i|,\qquad 2^r\le\FPdim(\D).
\end{equation}
If $\D$ is non-degenerate, then
\begin{equation}\label{eq:nondegenerate-tower}
\FPdim(\D_{A_r}^0)=\frac{\FPdim(\D)}{\left(\prod_i|G_i|\right)^2},\qquad 4^r\le\FPdim(\D).
\end{equation}
Note that we do not require the composites $\one\into A_i$ to be Galois.
\end{corollary}

\begin{proof}
The relative dimension formula gives $d(A_i)/d(A_{i-1})=|G_i|$ and hence the product \eqref{eq:product-degrees}, and strictness implies $|G_i|\ge2$. The fusion category $\D_{A_r}$ has dimension $\FPdim(\D)/d(A_r)$, which is at least one. This proves \eqref{eq:product-degrees}. For non-degenerate $\D$, the local-module dimension formula is
\[
\FPdim(\D_{A_r}^0)=\FPdim(\D)/d(A_r)^2
\]
by \cref{prop:local-center}. Again $\FPdim(\D_{A_r}^0)$ is at least one, proving \eqref{eq:nondegenerate-tower}.
\end{proof}


\section{Non-degeneracy, extremal realizations, and the core}
\label{sec:global}
\subsection{Dimension bounds and the extremal case}
We continue to write $C_{\D}(\E)$ for the centralizer in $\D$ of a fusion subcategory $\E\subset\D$, and $\cent(\D)=C_{\D}(\D)$ for the M\"uger center.

\begin{corollary}\label{cor:centralizer-bound}
Let $A$ be Galois in $\D$, with group $G$ and $\E=\langle A\rangle$. Then
\begin{equation}\label{eq:general-bound}
|G|^2\le\FPdim(\D)\,\FPdim(\E\cap\cent(\D)).
\end{equation}
If $\D$ is non-degenerate, this becomes $|G|^2\le\FPdim(\D)$. In the above relative setting, if $\C$ is non-degenerate and $B\into A$ is Galois, then
\begin{equation}\label{eq:relative-bound}
|\Gal(A/B)|\le\frac{\sqrt{\FPdim(\C)}}{d_{\C}(B)}.
\end{equation}
\end{corollary}

\begin{proof}
The identity \cite[Theorem 3.14]{DGNO10} gives
\[
\FPdim(\E)\FPdim(C_{\D}(\E))=\FPdim(\D)\FPdim(\E\cap\cent(\D)).
\]
Since $\E$ is symmetric, $\E\subset C_{\D}(\E)$, and $\FPdim(\E)=|G|$, giving \eqref{eq:general-bound}. To prove \eqref{eq:relative-bound}, take $\D=\C_B^0$ and $G=\Gal(A/B)$. By \cref{prop:local-center}, $\D$ is non-degenerate, so
\[
|\Gal(A/B)|^2 \le \FPdim(\D) =\frac{\FPdim(\C)}{d_{\C}(B)^2}. \qedhere
\]
\end{proof}

\begin{proposition}\label{prop:extremal}
Let $\D$ be non-degenerate and $A$ Galois with group $G$. The following are equivalent:
\begin{enumerate}
\item[(i)] $|G|^2=\FPdim(\D)$;
\item[(ii)] $\E=\langle A\rangle$ is Lagrangian (i.e. $\E=C_{\D}(\E)$);
\item[(iii)] $\D_A^0\simeq\Vec$;
\item[(iv)] there is a braided equivalence $\D\simeq\mathcal Z(\Vec_G^{\omega})$ for a normalized $3$-cocycle $\omega$, identifying $\E$ with the canonical $\Rep(G)$ and $A$ with its regular algebra.
\end{enumerate}
\end{proposition}

\begin{proof}
The centralizer identity gives equivalence of (i) and (ii), because $\E\subset C_{\D}(\E)$. The local dimension formula gives equivalence of (i) and (iii). Under these conditions the $G$-grading of $\M=\D_A$ is faithful and has neutral component $\Vec$ \cite[Proposition 4.56]{DGNO10}. If $X$ is a simple object in a homogeneous component, then $X\otimes X^*$ belongs to $\Vec$ and has unit with multiplicity one. Thus $X$ is invertible. Two simples in the same component differ by an invertible object of the neutral component and hence are isomorphic. There is therefore one simple invertible object for each $g\in G$.

Choosing these objects and product identifications, the associator is given by scalars $\omega(g,h,k)$. The pentagon is the $3$-cocycle identity, and changes of product identifications alter $\omega$ by a coboundary. Thus $\M\simeq\Vec_G^{\omega}$. The central lift of $F_A$ is a braided equivalence $\D\simeq\mathcal Z(\D_A)$ when $A$ is Lagrangian \cite[Corollary 4.1]{DMNO13}. This equivalence identifies $A$ with $\CC^G$ and $\E$ with the canonical $\Rep(G)$, proving (iv). Conversely the canonical $\Rep(G)$ in $\mathcal Z(\Vec_G^{\omega})$ is Lagrangian, as follows from the same crossed construction, and the center has dimension $|G|^2$.
\end{proof}

This recovers the established characterization of centers of pointed fusion categories in relative-realization language. In particular every finite group occurs in some non-degenerate braided fusion category. The restrictions in \cref{cor:centralizer-bound} concern a prescribed category and base. The associator $\omega$ affects the ambient crossed and braided structures even though the canonical regular algebra has the same ordinary group $G$.

\subsection{Maximal realizations and stable further extensions}
\begin{proposition}\label{prop:maximal}
Let $A$ be Galois in $\D$, with group $G$, and let $\M_e=\D_A^0$. The following are equivalent:
\begin{enumerate}
\item[(i)] $A$ has no proper Galois enlargement over the original unit;
\item[(ii)] $\langle A\rangle$ is maximal among Tannakian subcategories of $\D$;
\item[(iii)] $\M_e$ has no nontrivial $G$-stable Tannakian subcategory.
\end{enumerate}
A proper Galois extension over $A$ can still exist when these conditions hold, but in this case its composite over the original unit is not Galois.
\end{proposition}

\begin{proof}
The correspondence of \cref{cor:relative} and \cref{prop:prescribed} identifies proper Galois enlargements with larger Tannakian subcategories, proving (i)$\Leftrightarrow$(ii). A Galois extension over $A$ corresponds to a Tannakian subcategory of $\M_e$, and \cref{thm:restriction} says that the composite over $\one$ is Galois if and only if this subcategory is $G$-stable. This proves equivalence with (iii) and the final claim.
\end{proof}

Let $\E\subset\D$ be a maximal Tannakian subcategory,
with regular algebra $A$. The braided category underlying
the \emph{core of $\D$} is
\[
\Core_{\E}(\D)
:=
\bigl(C_{\D}(\E)\bigr)_A
\simeq\D_A^0.
\]
The braided equivalence class of $\Core_{\E}(\D)$ is independent of $\E$
\cite[Definition~5.8 and Theorem~5.9]{DGNO10}.
We denote a representative by $\Core(\D)$.

For a maximal realization, $\M_e$ is the braided category underlying the core of $\D$. The core also includes the image of $G$ in the group of isomorphism classes of braided autoequivalences of $\M_e$. This pair is independent of the maximal Tannakian subcategory up to the equivalence of \cite[Theorem~5.9]{DGNO10}. Proposition \ref{prop:maximal} interprets the $G$-action on $\M_e$ in terms of further Galois realizations, consistent with Proposition 5.18 of the same paper. Maximality excludes stable further realizations, rather than all further realizations over the enlarged base.

\begin{corollary}\label{cor:maximal-size}
If $\D$ is non-degenerate, all maximal Galois algebras in $\D$ have the same degree $d$ which satisfies 
\[
d^2 = \frac{\FPdim(\D)}{\FPdim(\Core(\D))}.
\]
On the other hand, Galois groups of distinct maximal Galois algebras need not be isomorphic.
\end{corollary}

\begin{proof}
For a maximal Galois algebra $A$, the braided equivalence $\D_A^0\simeq\Core(\D)$ and the local-module dimension formula give
\[
\FPdim(\Core(\D))=\FPdim(\D_A^0)=\frac{\FPdim(\D)}{d_{\D}(A)^2}
\]
which is independent of the choice of $A$. 
\end{proof}

\Cref{cor:maximal-size} determines the group order, but not the group. Examples of differing groups are discussed in \cite[Remark 2.2]{GN25}.

\begin{proposition}\label{prop:radical}
Let $S_\D$ be the set of maximal Tannakian subcategories of $\D$. Then
\[
\mathcal R=\bigcap_{\E\in S_\D}\E\subset\D.
\]
is itself Tannakian. Its regular algebra $A_{\rad}$ admits an inclusion into every maximal Galois algebra. Put $G_{\rad}=\Aut_{\alg,\D}(A_{\rad})$. Then every maximal realization group admits an epimorphism onto $G_{\rad}$. Every braided autoequivalence of $\D$ preserves the isomorphism class of $A_{\rad}$.
\end{proposition}

\begin{proof}
There are only finitely many fusion subcategories, since each is determined by a subset of the finite set of simple objects. The intersection is a fusion subcategory of any one of the Tannakian categories and is therefore Tannakian. Each inclusion $\mathcal R\subset\E$ gives a quotient of groups and a pullback inclusion of regular algebras. A braided autoequivalence permutes the maximal Tannakian subcategories, so preserves their intersection and the regular-algebra isomorphism class.
\end{proof}
The subcategory $\mathcal R$ is the Tannakian radical of Green--Nikshych, and $\D_{A_{\rad}}^0$ is their mantle \cite[Section 4]{GN25}. 

\section{Absolute Galois groups and compatible realizations}
\label{sec:absolute-galois}
The preceding criteria for Galois closure and common Galois enlargement lead us to ask when the finite \etal\ extensions in a braided fusion category can all be classified by finite sets with an action of a single finite group. In this section we characterize this possibility, as well as the weaker requirement that one Galois algebra contain copies of all Galois algebras, and then explain how compatible Tannakian towers yield profinite groups and recover the classical absolute Galois group. 

For a field $K$ with a chosen separable closure $K^{\mathrm{sep}}$, the absolute Galois group is
\[
G_K=\Aut_K(K^{\mathrm{sep}})
\cong\varprojlim_{\substack{K\subseteq M\subseteq K^{\mathrm{sep}}\\M/K\text{ finite Galois}
}}
\Gal(M/K)
\]
with structure maps given by restriction. Finite Galois subextensions have common Galois enlargements by taking composita. Furthermore, for every finite separable extension $E/K$, there exists a finite Galois subextension $K\subseteq M\subseteq K^{\mathrm{sep}}$ and a $K$-embedding $E\hookrightarrow M$. These facts yield the description of finite \etal\ $K$-algebras by finite continuous $G_K$-sets \cite{MilneFT,Stacks26}.

In our setting it is important to distinguish common Galois enlargement from existence of a Galois closure for each connected \etal\ algebra. By \cref{thm:closure}, a connected \etal\ algebra $R$ admits a Galois closure if and only if $c_{R,R}^2=\id_{R\otimes R}$. On the other hand, by \cref{thm:compositum}, two Galois algebras $A_1,A_2$ admit a common Galois enlargement whenever $c_{A_2,A_1}c_{A_1,A_2}=\id_{A_1\otimes A_2}$. While the first condition concerns the \emph{self-monodromy} of one algebra, the second concerns the mutual monodromy of two Galois algebras. 

\subsection{The embedding functor in a Tannakian subcategory} \label{abs:finite-etale}
As above let $\D$ be a braided fusion category with unit $\one$. Primarily we have in mind the case $\D=\C_B^0$ as above. Write $\Et(\D)$ for the category of commutative separable algebra objects and unital algebra maps in $\D$. By convention we allow the zero algebra which will correspond to the empty (finite) set. The connected objects of $\Et(\D)$ are the connected \etal\ algebras used above.

\begin{lemma}\label{abs:components}
Every nonzero object $R$ of $\Et(\D)$ is a finite product of connected \etal\ algebras. Its factors are unique up to permutation and algebra isomorphism.
\end{lemma}

\begin{proof}
By \cite[Remark~3.2(ii)]{DMNO13}, $R$ decomposes canonically as a finite product of connected \etal\ algebras. The units of these factors are the primitive idempotents of $\Hom_{\D}(\one,R)$, so the factors are unique up to permutation and algebra isomorphism.
\end{proof}

Fix a Tannakian subcategory $\E\subset\D$, denote by $A$ its regular algebra, and write $G=\Aut_{\alg,\D}(A)$. The following construction is a categorical version of embeddings of a finite separable field extension into a chosen Galois extension.

\begin{theorem}\label{abs:embedding-functor}
For $R\in\Et(\E)$ put
\[
 S_A(R)=\Hom_{\alg,\D}(R,A),\qquad g\cdot\xi=g\circ\xi\quad(g\in G).
\]
\begin{itemize}
\item[(i)] For an algebra map $u:R\to R'$, let $S_A(u)$ send $\xi:R'\to A$ to $\xi u$. These assignments give an equivalence
\begin{equation}\label{abs:finite-set-equivalence}
 S_A:\Et(\E)^{\opp}  \xrightarrow{\sim}\operatorname{Fin}(G\text{-}\mathrm{Set}),
\end{equation}
where the target category is finite left $G$-sets and equivariant maps. Connected algebras correspond to nonempty transitive sets. Every such algebra is isomorphic to $A^H$ for a
subgroup $H\le G$, and its embedding set is $G/H$. The extension $\one\into A^H$ is Galois if and only if $H\trianglelefteq G$, in which case its Galois group is $G/H$.

\item[(ii)] For the forgetful $U$ define the functor $\underline S_A:=U\circ S_A:\Et(\E)^{\opp} \rightarrow \operatorname{FinSet}$. Each $g\in G$ gives a natural automorphism $\alpha^g$ of $\underline S_A$ via
\[
\alpha^g_R:\underline S_A(R)\longrightarrow\underline S_A(R), \qquad \xi\longmapsto g\circ\xi
\]
and the resulting homomorphism
\begin{equation}\label{abs:automorphism-fiber}
G\xrightarrow{\sim}\Aut(\underline S_A),
\qquad g\longmapsto\alpha^g,
\end{equation}
is an isomorphism.
\end{itemize}
\end{theorem}

\begin{proof}
Choose a symmetric equivalence $\E\simeq\Rep(K)$ carrying $A$ to $\CC^K$ with left translation. Fullness of $\E$ in $\D$ allows us to write
\[
G=\Aut_{\alg,\D}(A)=\Aut_{\alg,\E}(A)\cong\Aut_{\alg,\Rep(K)}(\CC^K)\cong K,
\]
where right translations identify $K$ with $\Aut_{\alg,\Rep(K)}(\CC^K)$ by \cref{thm:recognition}. In particular, the elements of $G$ act on $\CC^K$ by
\begin{equation}\label{eq:right action convention}
(R_gf)(x)=f(xg),\qquad R_gR_h=R_{gh}.
\end{equation}

\emph{(i).} A commutative separable $K$-algebra is the function algebra $\CC^S$ of a finite $K$-set $S$. Algebra maps $\CC^S\to\CC^K$ are pullbacks along equivariant maps $K\to S$, which have the form $x\mapsto xs$ for a unique $s\in S$. If $\xi_s(f)(x)=f(xs)$, then
\[
R_g\xi_s=\xi_{gs}.
\]
Thus $S_A$ identifies $\CC^S$ with $S$, including its left group action, and identifies algebra maps contravariantly with equivariant maps. This proves the equivalence \eqref{abs:finite-set-equivalence}

We next verify the statements about connected algebras. Via the identification
\[
\Hom_{\D}(\one,R)\cong(\CC^S)^K,
\]
a $K$-invariant function on $S$ is constant on each orbit and can take independent values on different orbits. Thus this space has dimension $|K\backslash S|$, and $R$ is connected if and only if $S$ is nonempty and transitive. In that case, every $K$-equivariant map $p:K\to S$ is surjective, since its image is a nonempty $K$-stable subset of the transitive set $S$. The pullback $p^*:\CC^S\to\CC^K$ is therefore injective, hence every algebra map $R\to A$ is a monomorphism, so $S_A(R)$ consists of algebra embeddings.

Choosing $s\in S$ and putting $H=\operatorname{Stab}_G(s)$ gives $S\cong G/H$. The corresponding function algebra is $(\CC^G)^H$, so
\[
R\cong A^H,\qquad S_A(R)\cong G/H.
\]
By Proposition~\ref{prop:correspondence}, the algebra $A^H$ is Galois over $\one$ if and only if $H\trianglelefteq G$, in which case its group is $G/H$. This proves all the assertions in (i).

\emph{(ii).} Since $\E$ is full in $\D$, we have $\underline S_A=\Hom_{\Et(\E)}(-,A)$. By the Yoneda lemma, every natural automorphism $\alpha$ is postcomposition by the unique $g=\alpha_A(\id_A)\in\Aut_{\alg,\E}(A)=G$. Thus $\alpha_R(\xi)=g\circ\xi$, proving \eqref{abs:automorphism-fiber}.
\end{proof}

\begin{remark}
\label{abs:choices-base-change}
Within $\E\simeq\Rep(G)$, subgroups are realized by changing the base, whereas quotient groups are realized by Galois algebras over $\one$. For $H\le G$ and $R=A^H$,
\begin{equation}\label{abs:sector-base-change}
\E_R^0=\E_R\simeq\Rep(H),\qquad \Gal(A/R)=H,\qquad \Aut_{\alg,\D}(R)\cong N_G(H)/H.
\end{equation}
The equivalence takes an $R$-module to its component at the coset $H$, and $\E_R$ is a full braided subcategory of $\D_R^0$.

An algebra isomorphism $v:A\to A'$ identifies the embedding functors by $\xi\mapsto v\circ\xi$ and their groups by $g\mapsto vgv^{-1}$. Different choices of $v$ change the group identification by an inner automorphism.
\end{remark}

\subsection{A common group for all Galois realizations}
\label{abs:common-group}
Let $\D$ be a braided fusion category over $\CC$ with tensor unit $\one$. In general we continue to consider the case $\D=\C_B^0$ for a connected \etal\ algebra $B\in\C$. The set $\Tan(\D)$ of Tannakian fusion subcategories of $\D$ is finite: a fusion subcategory is determined by a subset of $\Irr(\D)$. The following criterion describes exactly when all Galois algebras can be included in one finite realization.

\begin{theorem}\label{abs:largest-galois}
The following conditions on $\D$ are equivalent:
\begin{enumerate}
\item[(i)] There is a Galois algebra $A_*$ into which every Galois algebra of $\D$ admits an algebra inclusion.
\item[(ii)] Every pair of Galois algebras admits a common Galois enlargement.
\item[(iii)] Every pair of Tannakian subcategories centralizes one another.
\item[(iv)] The join $\E_*:=\bigvee_{\E\in\Tan(\D)}\E$ is Tannakian.
\item[(v)] There is a unique maximal Tannakian subcategory of $\D$.
\end{enumerate}
When these conditions hold, $A_*$ is the regular algebra of $\E_*$, unique up to algebra isomorphism. A finite group is realizable as the Galois group of a Galois algebra in $\D$ if and only if it is isomorphic to a quotient of $G_*:=\Aut_{\alg,\D}(A_*)$.
\end{theorem}

\begin{proof}
Condition (i) implies (ii), and \cref{thm:compositum} identifies (ii) with (iii). Under (iii), take the join of the finitely many Tannakian subcategories one at a time. Each partial join centralizes the next subcategory, since centralizers are fusion subcategories. The same theorem then shows inductively that each join is Tannakian. This proves (iv). The regular algebra of $\E_*$ contains the regular algebra of every Tannakian subcategory by pullback along the corresponding group epimorphism, proving (i).

Condition (iv) gives a largest Tannakian subcategory and hence implies (v). Conversely, assume (v), and let $\E_{\max}$ be the unique maximal Tannakian subcategory. For any
$\E\in\Tan(\D)$, finiteness supplies a maximal Tannakian subcategory $\F$ containing $\E$. Uniqueness forces $\F=\E_{\max}$, so every $\E$ lies in $\E_{\max}$. Hence their join $\E_*$ equals $\E_{\max}$ and is Tannakian, proving (iv). Any algebra satisfying the conditions of (i) generates a Tannakian subcategory containing every member of $\Tan(\D)$, and hence generates $\E_*$. The regular algebra of $\E_*$ is unique up to isomorphism by \cref{cor:relative}.
Finally the fusion subcategories of $\Rep(G_*)$ are exactly the inflation images of $\Rep(G_*/N)$ for normal subgroups $N$. Their regular algebras give all realizations, again by
\cref{cor:relative}.
\end{proof}

\begin{remark}
\cref{abs:largest-galois} concerns Galois algebras over the original unit and determines $A_*$ up to algebra isomorphism. Proper Galois extensions $A_*\into C$ may still exist, but their composites $\one\into C$ are not Galois by \cref{prop:maximal}.

If there are several maximal Tannakian subcategories $\E_\lambda$, let $A_\lambda$ be their regular algebras and $G_\lambda=\Aut_{\alg,\D}(A_\lambda)$. Distinct maximal subcategories give algebras with no common Galois enlargement, since such an enlargement would generate a Tannakian subcategory containing both, contradicting maximality (\cref{thm:compositum}).
Each intersection $\E_\lambda\cap\E_\mu$ nevertheless determines a common quotient of $G_\lambda$ and $G_\mu$, after compatible choices of fiber functors. The Tannakian radical group is a quotient of every $G_\lambda$ by Proposition~\ref{prop:radical}.
\end{remark}

\subsection{A finite absolute Galois group}
\label{abs:all-etale}
Under the conditions of \cref{abs:largest-galois}, every Galois algebra in $\D$ embeds in a single Galois algebra $A_*$. Which connected \etal\ algebras also embed in $A_*$? By \cref{thm:closure}, these are precisely the algebras that admit a Galois closure in $\D$, since any such closure itself embeds in $A_*$. Every finite separable field extension admits a finite Galois closure. Let
\[
 \E_{\mathrm{sep}} :=\left\langle R:\ R\text{ is a connected \etal\ algebra in }\D\right\rangle
\]
be the smallest full fusion subcategory of $\D$ containing every connected \etal\ algebra $R$, regarded as an object of $\D$.

\begin{theorem}\label{abs:all-etale-theorem}
The following conditions are equivalent:
\begin{enumerate}
\item[(i)] Some Galois algebra $A$ contains a copy of every connected \etal\ algebra of $\D$.
\item[(ii)] Every connected \etal\ algebra admits a Galois closure, and every pair of Galois algebras admits a common Galois enlargement.
\item[(iii)] The fusion subcategory $\E_{\mathrm{sep}}$ is Tannakian.
\item[(iv)] For all connected \etal\ algebras $R,S$ in $\D$, including $R=S$, one has
\[
 c_{S,R}c_{R,S}=\id_{R\otimes S}.
\]
\end{enumerate}
If these conditions hold, $A$ is the regular algebra of $\E_{\mathrm{sep}}$, which is the unique maximal Tannakian subcategory, and
\begin{equation}\label{abs:whole-etale-equivalence}
 \Et(\D)=\Et(\E_{\mathrm{sep}}),\qquad
 \Et(\D)^{\opp} \simeq\operatorname{Fin}(G\text{-}\mathrm{Set}),\qquad
 G=\Aut_{\alg,\D}(A).
\end{equation}
The equivalence is given by $S_A$, and the underlying finite-set functor has automorphism group $G$.
\end{theorem}

\begin{proof}
Under (i), every generator of $\E_{\mathrm{sep}}$ belongs to the full Tannakian subcategory $\langle A\rangle$. Since $A$ is itself connected \etal, this gives $\E_{\mathrm{sep}}=\langle A\rangle$, proving (iii). Conversely, under (iii), a connected \etal\ algebra in $\E_{\mathrm{sep}}\simeq\Rep(G)$ is a function algebra $\CC^{G/H}$. Pullback along $G\to G/H$ embeds $\CC^{G/H}$ into the regular algebra, proving (i).

Condition (iii) implies (iv) by symmetry. Under (iv), \cref{thm:closure} says that each $\langle R\rangle$ is Tannakian. The centralizer property shows that $\langle R\rangle$ and $\langle S\rangle$ centralize for every pair $R,S$. Their join is therefore Tannakian by \cref{thm:compositum}. Only finitely many such subcategories are distinct, so their full join $\E_{\mathrm{sep}}$ is Tannakian. This proves (iii).

Condition (i) implies (ii), using \cref{thm:closure} for each included algebra and using $A$ as a common enlargement. Under (ii), \cref{abs:largest-galois} supplies a largest Tannakian subcategory $\E_*$. Every connected \etal\ algebra belongs to the Tannakian subcategory generated by its Galois closure, and hence to $\E_*$. Thus $\E_{\mathrm{sep}}\subset\E_*$, which proves (iii).

Every Tannakian subcategory is generated by its regular algebra, which is connected \etal. Thus $\E_{\mathrm{sep}}$, when Tannakian, contains all Tannakian subcategories. Finally \cref{abs:components} places every object of $\Et(\D)$ in $\E_{\mathrm{sep}}$. Fullness supplies equality of the algebra-map categories, and \cref{abs:embedding-functor} gives the equivalence and identifies the automorphism group of $\underline S_A$ with $G$.
\end{proof}

\begin{corollary} \label{abs:closed-base}
Under the equivalent conditions of \cref{abs:all-etale-theorem}, the only connected \etal\ algebra in $\D_A^0$ is its tensor unit $A$, up to algebra isomorphism.
\end{corollary}

\begin{proof}
A connected \etal\ algebra in $\D_A^0$ corresponds by \cref{prop:local-transitivity} to a connected \etal\ algebra $C$ in $\D$ equipped with an inclusion $A\into C$. The equality of
\etal\ categories puts $C$ in $\E_{\mathrm{sep}}=\langle A\rangle$, including its $A$-algebra structure. But $(\E_{\mathrm{sep}})_A\simeq\Vec$ by \eqref{abs:sector-base-change} with $H=1$. A connected commutative separable algebra in $\Vec$ is the tensor unit. Thus $C\cong A$ as an algebra over $A$.
\end{proof}


When the equivalent conditions of Theorem~\ref{abs:all-etale-theorem} hold, write
\[
 \Pi^{\mathrm{et}}(\D):=\Aut_{\alg,\D}(A)
\]
and call this the \emph{finite absolute Galois group of} $\D$. This group is well defined up to isomorphism by \cref{abs:choices-base-change}. In the relative setting, where the base \etal\ algebra is important, write  $\Pi^{\mathrm{et}}(\C,B)=\Pi^{\mathrm{et}}(\C_B^0)$, in which case the absolute Galois group classifies the finite \etal\ extensions over $B$. \cref{abs:closed-base} shows that passage to $A$ leaves no proper connected \etal\ extension but the local category $\D_A^0$ can still have nontrivial objects. If $\D$ is non-degenerate, \cref{cor:centralizer-bound} implies $|\Pi^{\mathrm{et}}(\D)|^2\le\FPdim(\D)$.

\begin{remark}
Let $\C$ be a braided fusion category over $\CC$, let $B\in\C$ be connected \etal, and put $\D=\C_B^0$. Assume that $\D$ satisfies the equivalent conditions of \cref{abs:all-etale-theorem}, and let $A$ be the regular algebra of its \etal\ part $\E_{\mathrm{sep}}$. Through the algebra-over-$B$ correspondence, $A$ is a connected \etal\ algebra in $\C$ with a Galois
inclusion $B\into A$.

Every Tannakian subcategory of $\D$ is generated by its connected \etal\ regular algebra, so every such subcategory lies in $\E_{\mathrm{sep}}$. In particular, the Tannakian radical $\mathcal R$ of $\D$ is contained in $\E_{\mathrm{sep}}$. Under our assumptions, $\E_{\mathrm{sep}}$ is the unique maximal Tannakian subcategory, hence $\mathcal R=\E_{\mathrm{sep}}$, and their regular algebras satisfy $A_{\rad}\cong A$. By the definition of the mantle \cite[Section~4.1]{GN25},
\[
\operatorname{Mantle}(\C_B^0) \simeq(\C_B^0)_A^0\simeq\C_A^0,
\]
where transitivity of local base change gives $(\C_B^0)_A^0\simeq\C_A^0$ by \cref{prop:local-transitivity}. Thus $\Pi^{\mathrm{et}}(\C,B)$ is the radical group of $\C_B^0$, and Corollary~\ref{abs:closed-base}
shows that this mantle has no connected \etal\ algebras other than its tensor unit $A$. The mantle itself may still be nontrivial.
\end{remark}

\begin{example}\label{abs:two-obstructions}
The toric-code algebras $\one\oplus e$ and $\one\oplus m$ of \cref{ex:toric} each admit a Galois closure, but their mutual monodromy is nontrivial. They therefore violate the common-enlargement condition of Theorem~\ref{abs:largest-galois}. A different obstruction occurs in $SU(2)_{10}$. By \cref{prop:su-two}, its only Galois algebra over the unit is the unit, so \cref{abs:largest-galois} applies with $G_*=1$. However, the connected \etal\ algebra $V_0\oplus V_6$ of \cref{ex:e-six} has no Galois closure there. Thus \cref{abs:all-etale-theorem} does not apply: the group classifying all Galois realizations does not classify all connected \etal\ algebras in $SU(2)_{10}$. The self-monodromy and mixed-monodromy requirements in that theorem address these two obstructions separately.
\end{example}

\subsection{Compatible towers and profinite reconstruction}
\label{sec:absolute-profinite}
An infinite absolute Galois group requires unbounded finite realizations. For this subsection, let $\mathcal T$ be an essentially small rigid semisimple braided $\CC$-linear category with finite-dimensional morphism spaces and simple unit, and assume that every finite set of objects belongs to a fusion subcategory. Let $(\E_i)_{i\in I}$ be a family of full finite Tannakian subcategories, indexed by a small directed partially ordered set, with $\E_i\subset\E_j$ for $i\le j$. Put $\E=\bigcup_i\E_i$. Directedness makes $\E$ a full symmetric tensor subcategory of $\mathcal T$. Choose a symmetric fiber functor $\omega:\E\to\Vec_{\CC}$, that is, an exact
faithful $\CC$-linear strong symmetric tensor functor to finite-dimensional vector spaces. We automatically get compatible fiber functors at all finite stages.

Explicitly, $\Aut^{\otimes}(\omega)$ consists of invertible natural transformations $a=(a_X)_{X\in\E}$ such that
\[
a_{X\otimes Y}\omega_2(X,Y) =\omega_2(X,Y)(a_X\otimes a_Y),\qquad a_{\one}\omega_0=\omega_0,
\]
where $\omega_2$ and $\omega_0$ are the tensor and unit isomorphisms of $\omega$. Define $G_i=\Aut^{\otimes}(\omega|_{\E_i})$. Finite Tannakian reconstruction identifies $\E_i$ with $\Rep_{\CC}(G_i)$. The following is a specialization of the standard Tannakian and Galois-category theorems \cite[Theorem~2.11 and Proposition~2.21]{DM82} \cite[Section~58.3]{Stacks26}.

\begin{theorem} \label{thm:absolute-profinite}
Restriction gives surjective homomorphisms $G_j\onto G_i$ for $i\le j$, and there is an isomorphism
\begin{equation}\label{eq:absolute-profinite}
\Pi_{\E,\omega}:=\Aut^{\otimes}(\omega)\cong\varprojlim_iG_i.
\end{equation}
With the inverse-limit topology, $\Pi_{\E,\omega}$ is profinite and
\[
\E\simeq\Rep^{\mathrm{fin}}_{\CC}(\Pi_{\E,\omega}),
\]
where $\Rep^{\mathrm{fin}}_{\CC}(\Pi_{\E,\omega})$ consists of finite-dimensional representations with finite image and open kernel. If $\Et(\E)$ denotes the category of commutative separable algebra objects in $\E$, then
\[
\Et(\E)^{\opp}\simeq\{\text{finite continuous $\Pi_{\E,\omega}$-sets}\}.
\]
The fiber functor on this opposite category sends $R$ to $\Hom_{\alg,\CC}(\omega(R),\CC)$.
\end{theorem}

\begin{proof}
Write $\omega_i=\omega|_{\E_i}$. The full tensor inclusion $\E_i\subset\E_j$ corresponds, under reconstruction using these fiber functors, to inflation along a homomorphism $p_{ji}:G_j\to G_i$. The morphism $p_{ji}$ is surjective, since if its image were a proper subgroup $H<G_i$ then the permutation representation $\CC^{G_i/H}$ would have a one-dimensional $G_i$-invariant subspace and a larger $H$-invariant subspace, contradicting full faithfulness on morphisms from the unit. The maps $p_{ji}$ compose because they are restrictions of natural transformations. A compatible family of elements of the $G_i$ determines an automorphism on every $\omega(X)$. One checks naturality and the tensor identities, proving \eqref{eq:absolute-profinite}.

Put $\Pi=\Pi_{\E,\omega}$. A cofiltered inverse system of nonempty finite sets with surjective transition maps has surjective projections from its limit, by compactness. Thus $\Pi\onto G_i$ for every $i$. The representations supplied by objects of $\E_i$ factor through $G_i$. Conversely, the open kernel of a finite-image representation of $\Pi$ contains $\ker(\Pi\to G_i)$ for some $i$, because these kernels form a neighborhood basis of the identity. The representation therefore factors through $G_i$ and comes from $\E_i$. For objects in a common stage, $\Pi$-equivariance of a linear map is equivalent to $G_i$-equivariance, which proves full faithfulness and hence the tensor equivalence.

Under this equivalence a commutative separable algebra has the form $\CC^X$ for a finite set $X$, and its $\Pi$-action permutes its primitive idempotents. These permutations give a continuous action on $X$. Conversely, a finite continuous $\Pi$-set factors through some $G_i$ and its function algebra belongs to $\E_i$. Algebra homomorphisms between function algebras are pullbacks along maps of their finite sets. This proves the equivalence with finite continuous $\Pi$-sets and the fiber-functor formula.
\end{proof}

The compatible regular algebras also define an ind-algebra in $\Ind(\E)$, the category obtained by adjoining filtered colimits. Using $\omega$, choose the regular algebra $A_i$ corresponding to $\CC^{G_i}$, together with the algebra map $\omega(A_i)\to\CC$ corresponding to evaluation at $1\in G_i$. Pullback along $p_{ji}$ gives coherent algebra inclusions $A_i\into A_j$. Their filtered colimit is the commutative ind-algebra
\begin{equation}\label{eq:absolute-ind-algebra}
\Omega_{\E,\omega}=\varinjlim_iA_i,
\end{equation}
and $\Hom(\one,\Omega_{\E,\omega})=\CC$. Extending the equivalence $\E\simeq\Rep_{\CC}^{\mathrm{fin}}(\Pi)$ of \cref{thm:absolute-profinite} to ind-categories identifies
$\Omega_{\E,\omega}$ with the algebra of locally constant functions $\Pi\to\CC$, equipped with left translation. We have
\begin{equation}\label{eq:absolute-ind-automorphisms}
\Aut_{\alg,\Ind(\E)}(\Omega_{\E,\omega})\cong\Pi.
\end{equation}
For $N_i=\ker(\Pi\to G_i)$ the $N_i$-invariant locally constant functions on $\Pi$
are precisely those factoring through $\Pi\to G_i$, and hence form the subalgebra corresponding to $A_i$. Every $\Pi$-equivariant algebra automorphism therefore preserves each $A_i$. The restriction to $\CC^{G_i}$ is right translation by a unique $g_i\in G_i$, and compatibility is the equation $p_{ji}(g_j)=g_i$. Conversely, such a compatible family acts on the colimit. With the convention $R_gf(x)=f(xg)$ we have $R_gR_h=R_{gh}$ (as in \eqref{eq:right action convention}) giving the group isomorphism in \eqref{eq:absolute-ind-automorphisms}. The topology defined by restriction to the $A_i$ is the profinite topology in \eqref{eq:absolute-profinite}.

If all $\E_i$ lie in one fixed fusion category $\D$, then $\E$ is already a finite Tannakian subcategory, and $\E_i=\E$ for some $i$. To see this, only finitely many isomorphism classes of simple objects occur in $\E$, and directedness ensures that some $\E_i$ contains a representative of each. Thus the inverse limit in \eqref{eq:absolute-profinite} is finite. The compact objects of $\Ind(\D)$ are the objects of $\D$. Hence every finite Tannakian subcategory of $\Ind(\D)$ consisting of compact objects is already contained in $\D$.

\medskip
\noindent\emph{Recovery of the classical absolute Galois group.}
Fix a field $K$, a separable closure $K^{\mathrm{sep}}$, and write $G_K=\Gal(K^{\mathrm{sep}}/K)$. As $L$ ranges over the finite Galois subextensions of $K^{\mathrm{sep}}/K$, inflation gives compatible full symmetric tensor embeddings
\[
\Rep_{\CC}(\Gal(L/K))\into\Rep^{\mathrm{fin}}_{\CC}(G_K).
\]
Every object of $\Rep^{\mathrm{fin}}_{\CC}(G_K)$ is obtained by inflation from $\Rep_{\CC}(\Gal(L/K))$ for some finite Galois subextension $L/K$ of $K^{\mathrm{sep}}/K$. Indeed, every finite-image continuous representation of $G_K$ has open kernel containing $\Gal(K^{\mathrm{sep}}/L)$ for some finite Galois subextension $L/K$. Let $\omega_K$ be the usual forgetful fiber functor on $\Rep^{\mathrm{fin}}_{\CC}(G_K)$ and put $\Pi_K=\Aut^{\otimes}(\omega_K)$. Theorem~\ref{thm:absolute-profinite} gives
\[
\Pi_{K}\cong\varprojlim_{L/K\ \mathrm{finite\ Galois}}\Gal(L/K)
\cong G_K.
\]
Restriction to the finite Galois subextensions $L/K$ identifies
$G_K$ with $\varprojlim_L\Gal(L/K)$. Conversely, a compatible
family of automorphisms of these fields extends uniquely to
$K^{\mathrm{sep}}$, since their union is $K^{\mathrm{sep}}$.
The construction of \cref{sec:classical-fields} is compatible
with inflation and sends a finite \etal\ $K$-algebra $T$ to
\[
\CC^{\Hom_{K\text{-alg}}(T,K^{\mathrm{sep}})}.
\]
The associated finite continuous $G_K$-set is
$\Hom_{K\text{-alg}}(T,K^{\mathrm{sep}})$, with action
$\gamma\cdot x=\gamma\circ x$.
Thus the categorical reconstruction recovers $G_K$ together
with its finite quotients $\Gal(L/K)$ and their restriction maps.

\section{Concrete realizations and modular applications}\label{sec:modular-applications}
In this final section we apply the recognition, closure, and base-change results developed above to explicit classes of braided fusion categories. We will see that for pointed categories, realizability is described by isotropic subgroups, and that in unitary modular categories Hopf-link evaluations provide numerical criteria for closure and common enlargement. We then classify Galois algebras in $SU(2)_k$ and identify the local categories over subgroup bases in twisted finite-group doubles.

\subsection{A realization test for pointed categories}
\label{sec:pointed}
A pointed braided fusion category is characterized by a finite abelian group $L$ of simple objects, and a braiding given by a quadratic form $q:L\to\CC^\times$.  Write $\C(L,q)$ for the corresponding category. The associated symmetric bicharacter is
\[
b(x,y)=\frac{q(x+y)}{q(x)q(y)}.
\]
A subgroup $U\le L$ is \emph{isotropic} if $q|_U=1$, a condition equivalent to the full pointed subcategory on $U$ being Tannakian \cite[Appendix D]{DGNO10}.

\begin{proposition}\label{prop:pointed}
In $\C(L,q)$, Galois algebras are classified, up to isomorphism, by isotropic subgroups $U\le L$. Their underlying objects and groups are
\begin{equation}\label{eq:pointed-realization}
A_U=\bigoplus_{u\in U}u,
\qquad \Gal(A_U/\one)=\widehat U=\Hom(U,\CC^\times).
\end{equation}
Two such algebras corresponding to isotropic subgroups $U, V$ have a common Galois enlargement iff $U\times V\subset b^{-1}(1)$, in which case their least common Galois enlargement is $A_{U+V}$ and we have
\begin{equation}\label{eq:pointed-fiber}
\widehat{U+V}\cong\widehat U\times_{\widehat{U\cap V}}\widehat V.
\end{equation}
If $W\le L$ is isotropic and $B=A_W$, then
\begin{equation}\label{eq:pointed-base}
\C(L,q)_B^0\simeq\C(W^\perp/W,\bar q),\qquad W^\perp=\{x\in L:b(x,W)=1\}
\end{equation}
where $\bar q:W^\perp/W\to\CC^\times$ is defined by $\bar q(x+W)=q(x)$. Hence the groups realizable over $B$ are the character groups of isotropic subgroups of $W^\perp/W$.
\end{proposition}

\begin{proof}
Fusion subcategories of a pointed category correspond to subgroups of $L$, the Tannakian subcategories correspond to isotropic subgroups, and the category on $U$ is symmetrically equivalent to $\Rep(\widehat U)$. Its regular object contains each simple character with unit multiplicity, giving \eqref{eq:pointed-realization} with the algebra structure transported from the regular function algebra. The automorphism associated to $\chi\in\widehat U$ acts on the summand $u$ by $\chi(u)$.

The monodromy between simples $u$ and $v$ is multiplication by $b(u,v)$. Thus \cref{thm:compositum} applies only when $b(U,V)=1$. The sum is then isotropic because $q(u+v)=q(u)q(v)b(u,v)=1$. A character of $U+V$ restricts to compatible characters of $U$ and $V$, and conversely compatible characters allow for $\chi(u+v)=\chi_U(u)\chi_V(v)$, independently of the decomposition, giving \eqref{eq:pointed-fiber}.

For \eqref{eq:pointed-base} free-module adjunction gives
\[
\Hom_B(F_B(x),F_B(y))\cong\Hom_{\C(L,q)}(x,y\otimes B).
\]
This space has dimension one if $x-y\in W$ and zero otherwise. In particular the free modules on simples are simple, and every simple module occurs in such a module because the free-module functor is dominant. For $x,y\in L$, the simple $B$-modules $F_B(x)$ and $F_B(y)$
are isomorphic if and only if $x-y\in W$, so their isomorphism classes are indexed by $L/W$. Their underlying objects are sums over the corresponding $W$-coset, so as $B$-modules they have dimension one. By \cref{prop:centralizing-free}, locality is the condition $b(x,W)=1$, and the restricted free functor preserves the braiding, thus the simple local modules are indexed by $W^\perp/W$ with tensor product given by addition and the self-braiding induced by $q$. Finally the quadratic form descends since $q(x+w)=q(x)$ for $x\in W^\perp$, $w\in W$ which in turn determines the braided equivalence and the final realization statement.
\end{proof}

\begin{remark}
In a skeletal description with associator $\omega$ and braiding scalars $c$, multiplication on $A_U$ is given by nonzero scalars $\mu(u,v)$. With the convention that the associator acts by $\omega(u,v,w)$, associativity and braided commutativity of multiplication require
\begin{align}
\mu(u,v)\mu(u+v,w)&=\omega(u,v,w)\mu(v,w)\mu(u,v+w),\label{eq:twisted-assoc}\\
\mu(u,v)&=c(u,v)\mu(v,u).\label{eq:twisted-comm}
\end{align}
The isotropy condition says that the restricted abelian cocycle is a coboundary, so such multiplication exists. For two choices of multiplication $\mu$ and $\mu'$, the ratio
$\mu'/\mu$ is a symmetric $2$-cocycle on $U$. The abelian extension defined by this cocycle splits because $\CC^\times$ is divisible, so the cocycle is a coboundary. Hence the algebra is unique up to a diagonal algebra isomorphism. \end{remark}

\subsection{Hopf links and simultaneous realization}
Let $\D$ denote a unitary modular tensor category. Thus $\D$ is a fusion category with a finite-dimensional $C^*$-category structure, unitary tensor constraints and non-degenerate braiding, and a canonical positive ribbon structure. Write $d(X)=d_{\D}(X)$ (categorical and Frobenius--Perron dimensions agree). For extensions over a connected \etal\ base $B\in\C$ take $\D=\C_B^0$ and assume that this local module category is unitary modular. For objects $X,Y$ put
\begin{equation}\label{eq:hopf-evaluation}
M_{X,Y}=c_{Y,X}c_{X,Y},\qquad \mathsf H(X,Y)=\tr_{X\otimes Y}(M_{X,Y}).
\end{equation}
The categorical trace $\mathsf H(X,Y)$ evaluates the oriented zero-framed Hopf link colored by $X$ and $Y$. Here crossings represent braiding morphisms, and closing the strands corresponds to taking the categorical trace. A zero-framed unknot colored by $X$ therefore has value $d(X)$, and the corresponding two-component unlink has value $d(X)d(Y)$. Write $f^*$ for the adjoint of a morphism $f$ with respect to the $C^*$-structure of $\D$.

\begin{lemma}\label{lem:hopf-positive}
For all $X,Y\in\D$,
\begin{equation}\label{eq:hopf-distance}
\tr\bigl((M_{X,Y}-\id)^*(M_{X,Y}-\id)\bigr) =2\bigl(d(X)d(Y)-\operatorname{Re}\mathsf H(X,Y)\bigr)
\end{equation}
hence
\[
\mathsf H(X,Y)=d(X)d(Y)\quad\Longleftrightarrow\quad M_{X,Y}=\id.
\]
\end{lemma}
\begin{proof}
Since the braiding is unitary, $M=M_{X,Y}$ satisfies
\[
(M-\id)^*(M-\id)=M^*M-M^*-M+\id=2\id-M-M^*
\]
proving \eqref{eq:hopf-distance}. The categorical trace is faithful and positive: on an object $W=\bigoplus_i X_i^{\oplus n_i}$ the trace is $\sum_i d(X_i)\operatorname{Tr}_{n_i}$, with every $d(X_i)>0$. To finish the proof note that faithfulness and positivity of the trace imply that $\tr((M-\id)^*(M-\id))=0$ if and only if $M=\id$.\end{proof}

The lemma is the unitary form of the centralizer criterion in terms of the $S$-matrix, cf.\ \cite[Proposition~C.3]{DGNO10}. Consequences for realization use the closure and compositum theorems proved above.

\begin{corollary}\label{cor:hopf-realization}
A connected \etal\ algebra $R$ in $\D$ admits a Galois closure in $\D$ if and only if
\begin{equation}\label{eq:hopf-closure}
\mathsf H(R,R)=d(R)^2.
\end{equation}
For $r\ge2$, Galois algebras $A_1,\ldots,A_r$ admit a common Galois enlargement in $\D$ if and only if
\begin{equation}\label{eq:hopf-common}
\mathsf H(A_i,A_j)=d(A_i)d(A_j)\qquad(i<j).
\end{equation}
When this holds, the regular algebra of $\bigvee_i\langle A_i\rangle$ is a least common Galois enlargement up to isomorphism.
\end{corollary}

\begin{proof}
By \cref{lem:hopf-positive}, equation \eqref{eq:hopf-closure} is equivalent to $c_{R,R}^2=\id$. Apply \cref{thm:closure}. The same lemma identifies \eqref{eq:hopf-common} with centralization of each pair of generating objects. Centralizers are fusion subcategories, so \eqref{eq:hopf-common} is equivalent to pairwise centralization of the Tannakian subcategories $\langle A_i\rangle$. Their join is then Tannakian, by iterating the argument of \cref{thm:compositum}. Indeed the join of two centralizing Tannakian subcategories is Tannakian, and centralizes every remaining subcategory. The regular algebra of the full join contains copies of all the $A_i$. Conversely, any common Galois enlargement generates a Tannakian subcategory containing all the $A_i$, so $c_{A_j,A_i}c_{A_i,A_j}=\id_{A_i\otimes A_j}$ for every $i<j$. The same generated-subcategory argument proves minimality.
\end{proof}

These tests are computable from modular data once the algebra objects are known. For simples $X_i$, set
\[
\mathfrak d=\sqrt{\FPdim(\D)},\qquad
S_{ij}=\mathfrak d^{-1}\mathsf H(X_i,X_j).
\]
If $X=\bigoplus_i x_iX_i$ and $Y=\bigoplus_jy_jX_j$, additivity of trace gives
\begin{equation}\label{eq:hopf-matrix}
\mathsf H(X,Y)=\mathfrak d\sum_{i,j}x_iS_{ij}y_j,
\qquad d(X)=\sum_i x_i d(X_i).
\end{equation}
Thus \eqref{eq:hopf-closure} and \eqref{eq:hopf-common} compare a Hopf-link evaluation with the corresponding unlink evaluation. These equalities determine whether a given connected \etal\ algebra admits a Galois closure and whether given Galois algebras admit a common Galois enlargement. 

\begin{remark}\label{rem:tannakian-links}
The restriction of the positive pivotal structure to a Tannakian fusion subcategory is the standard positive structure on $\Rep(G)$. Both structures give the ordinary dimensions of representations, and a pseudo-unitary fusion category has a unique positive spherical structure \cite[Proposition~9.5.1]{EGNO15}. The associated ribbon twist is therefore identity. In the graphical calculus of $\D$, a zero-framed link whose
components are colored by objects $X_1,\ldots,X_s$ of this subcategory represents the morphism $\bigl(\prod_i d(X_i)\bigr)\id_{\one}$. Indeed, a symmetric fiber functor sends crossings to ordinary interchanges and twists to identity maps, so each closed component contributes $\dim\omega(X_i)=d(X_i)$. In particular, a knot colored only by a Galois algebra $A$ evaluates to $d(A)$. The link tests above involve the mutual monodromy of different realizations or of an algebra with other objects of $\D$.
\end{remark}

\subsection{Galois algebras in $SU(2)_k$}
Let $\D=SU(2)_k$ be the standard unitary modular category at level $k\ge1$. Its simples are $V_0,\ldots,V_k$, with $V_0=\one$, and each is self-dual. The fusion and ribbon formulas in \cite[Section 6]{KO02} give
\begin{equation}\label{eq:su-two-fusion}
V_i\otimes V_j\cong\bigoplus_{\substack{|i-j|\le l\le\min(i+j,2k-i-j)\\l\equiv i+j\ (\mathrm{mod}\ 2)}}V_l,
\end{equation}
\begin{equation}\label{eq:su-two-data}
d(V_j)=\frac{\sin((j+1)\pi/(k+2))}{\sin(\pi/(k+2))}, \qquad \theta_{V_j}=\exp\!\left(\frac{\pi i j(j+2)}{2(k+2)}\right)\id_{V_j}.
\end{equation}

\begin{proposition}\label{prop:su-two}
For $k\ge1$, the Galois algebras over the unit in $SU(2)_k$ are the unit algebra and, when $4\mid k$, the algebra
\[
A_k=V_0\oplus V_k.
\]
When $4\mid k$, the algebra $A_k$ is unique up to algebra isomorphism and has group $C_2$. For $4\nmid k$ there is no nontrivial Galois algebra over the unit.
\end{proposition}

\begin{proof}
By \cref{cor:relative}, it suffices to determine the Tannakian fusion subcategories. Suppose such a subcategory contains a noninvertible simple object $V_j$. Then $1\le j\le k-1$, and \eqref{eq:su-two-fusion} puts $V_2$ in $V_j\otimes V_j^*$, and thus $V_2$ belongs to this Tannakian subcategory. But
\[
\theta_{V_2}=\exp\!\left(\frac{4\pi i}{k+2}\right)\id_{V_2}\ne\id_{V_2},
\]
contradicting the triviality of twists in a Tannakian subcategory (\cref{rem:tannakian-links}). Hence all its simples are invertible. Formula \eqref{eq:su-two-data} shows that the only invertible simples are $V_0$ and $V_k$, and \eqref{eq:su-two-fusion} gives $V_k^{\otimes2}=V_0$. The rank-two subcategory they generate is Tannakian iff its quadratic form is trivial, and by \cref{sec:pointed} this is equivalent to
\[
\theta_{V_k}=\exp(\pi i k/2)\id_{V_k}=\id_{V_k},
\]
or $4\mid k$. In this case the regular algebra of this subcategory is $V_0\oplus V_k$, with Galois group $C_2$. Uniqueness follows from \cref{cor:relative}. Note that this agrees with the unique algebra structure in \cite[Theorem 6.5]{KO02}.
\end{proof}

\begin{example}\label{ex:e-six}
At level $10$, the connected \etal\ algebra corresponding to $E_6$ is $R=V_0\oplus V_6$ \cite[Section 6]{KO02}. Direct calculation from \eqref{eq:su-two-data} gives
\[
d(V_6)=2+\sqrt3,\qquad
d(R)=3+\sqrt3,\qquad
\dim\End(R)=2.
\]
Thus $\Delta(R)=1+\sqrt3>0$, and $R$ is not Galois. Moreover, $R$ admits no Galois closure in $SU(2)_{10}$ since an algebra contained in a Tannakian category has integral Frobenius--Perron dimension, whereas $d(R)$ is not an integer. 
\end{example}

\subsection{Intermediate bases in twisted finite-group doubles}
Let $G$ be finite and take a normalized $\omega\in Z^3(G,U(1))$ for $U(1)$ the complex unit circle under multiplication. The pointed fusion category $\Vec_G^\omega$ has simple objects $\delta_g$, tensor product $\delta_g\otimes\delta_h=\delta_{gh}$, and associator given by $\omega(g,h,l)$. Its center
\[
\D_G^\omega=\mathcal Z(\Vec_G^\omega)
\]
is unitary modular. Its canonical Tannakian subcategory $\Rep(G)$ consists of central objects whose underlying graded vector space is concentrated at the identity component. Let $A=\CC^G$ be the regular algebra of $\Rep(G)$. For $H\le G$ put $E_H=A^H=\CC^{G/H}$, with its left-translation $G$-action.

\begin{corollary}\label{cor:subgroup-double}
For every subgroup $H\le G$ there is a braided equivalence
\begin{equation}\label{eq:subgroup-double}
\bigl(\D_G^\omega\bigr)_{E_H}^0
\simeq\mathcal Z(\Vec_H^{\omega|_H})
\end{equation}
identifying $E_H\into A$ with the regular $H$-algebra in $\mathcal Z(\Vec_H^{\omega|_H})$. In particular,
\begin{equation}\label{eq:subgroup-double-dim}
\Gal(A/E_H)=H,\qquad
\FPdim\bigl((\D_G^\omega)_{E_H}^0\bigr)=|H|^2.
\end{equation}
For $H\le K\le G$, the braided equivalence $(\D_G^\omega)_{E_K}^0\simeq\mathcal Z(\Vec_K^{\omega|_K})$ sends $E_H$, regarded as an algebra over $E_K$, to the function algebra $\CC^{K/H}$ with left translation by $K$. Passing first to $E_K$ and then to $E_H$ gives the same braided equivalence class of local categories as passing directly to $E_H$.
\end{corollary}


\begin{proof}
The braided equivalence \eqref{eq:subgroup-double} of \cite[Theorem~2.11]{DS16} takes the summand indexed by $H\in G/H$. This equivalence therefore sends $A=\CC^G$ to the regular $H$-algebra $\CC^H$. Right translations give $\Gal(A/E_H)=H$, and the center dimension formula gives $\FPdim(\mathcal Z(\Vec_H^{\omega|_H}))=|H|^2$.

For $H\le K\le G$, the fiber of $G/H\to G/K$ over $K$ is $K/H$. Hence the equivalence for $K$ sends $E_H$ to $\CC^{K/H}$ with its left $K$-action. The assertion about successive base changes follows from \cref{prop:local-transitivity}.
\end{proof}

Intermediate bases therefore retain the subgroup and its restricted associativity class. For $H=1$ the local category is $\Vec$, and for $H=G$ it is $\D_G^\omega=\mathcal Z(\Vec_G^\omega)$, since $E_G=\one$. When $H$ is not normal, the base $E_H$ is still connected \etal, and \eqref{eq:subgroup-double} applies even though $\one\into E_H$ is not Galois. For every $H\le G$, we have $\Aut_{\alg,\D_G^\omega}(E_H\mid\one)\cong N_G(H)/H$ by \cref{prop:correspondence}.

\begin{remark}
\label{rem:gauge-lifting}
Take
\[
(L,N_L)=(C_4,2C_4)
\quad\text{or}\quad (C_2\times C_2,C_2\times\{0\}), \qquad \D_L=\mathcal Z(\Vec_L).
\]
In the canonical subcategory $\Rep(L)\subset\D_L$, consider the tower
\[
\one\into A_L:=\CC^{L/N_L}\into C_L:=\CC^L.
\]
Both steps are Galois with group $C_2$, and the composite is Galois with group $L$. By Proposition~\ref{prop:correspondence} and Theorem~\ref{thm:restriction}, restriction gives
\[
1\longrightarrow N_L\longrightarrow L \longrightarrow L/N_L\longrightarrow1.
\]
The class of this extension in $H^2(C_2,C_2)$, with trivial coefficient action, is nonzero for $C_4$ and zero for $C_2\times C_2$, giving the two splitting possibilities in Proposition~\ref{prop:splitting}. Corollary~\ref{cor:subgroup-double} gives, in both cases,
\[
(\D_L)_{A_L}^0\simeq\mathcal Z(\Vec_{C_2}), \qquad (\D_L)_{C_L}^0\simeq\Vec.
\]
The standard finite-gauge partition function on a connected closed oriented three-manifold $M$ is
\begin{equation}\label{eq:gauge-count}
Z_L(M)=\frac{|\Hom(\pi_1(M),L)|}{|L|}
\end{equation}
which equals the Turaev--Viro invariant associated with $\Vec_L$ and the Reshetikhin--Turaev invariant associated with $\D_L$ \cite{FQ93,TV13}. Since $\pi_1(\mathbb{RP}^3)=C_2$, counting elements whose square is the identity gives
\[
Z_{C_4}(\mathbb{RP}^3)=\frac24=\frac12, \qquad Z_{C_2\times C_2}(\mathbb{RP}^3)=\frac44=1.
\]
Thus the two towers have the same successive Galois groups and equivalent local categories after each step, while their restriction classes and ambient three-manifold invariants differ.
\end{remark}

\section{Further questions}
\label{sec:questions}
Above we reduce a prescribed realization problem to concrete structure in a local module category and give explicit modular applications. The principal further problem concerns compatibility with the higher obstruction theory for reconstructing modular categories.

For a unitary modular category $\mathcal B$ and a homomorphism $\rho:G\to\Aut^{\br}(\mathcal B)$ into isomorphism classes of braided tensor autoequivalences, the gauge theory of \cite{CGPW16} admits an obstruction
\[
O_3(\rho)\in H^3(G,\operatorname{Inv}(\mathcal B)),
\]
where $\operatorname{Inv}(\mathcal B)$ is the group of invertible simple objects, with the action induced by $\rho$. If $O_3(\rho)$ vanishes, then after a choice of lift data, there is a further obstruction $O_4\in H^4(G,U(1))$. When these obstructions vanish, the associated crossed extensions can be equivariantized to obtain modular categories with a regular Galois algebra and neutral local category $\mathcal B$.

\begin{problem}\label{prob:higher-towers}
For successive Galois extensions with prescribed finite restriction homomorphisms, determine compatibility conditions on the categorical actions, the classes $O_3,O_4$, and their trivializations that reconstruct the prescribed tower. Relate these conditions to the stabilizer criterion of \cref{thm:restriction} and the group-extension class of \cref{prop:splitting}, while allowing the neutral local category to change at each step.
\end{problem}
The $H^2$-class in \cref{prop:splitting} controls a section of an already constructed group extension. The higher classes control the construction of the ambient crossed tensor structures. A compatible reconstruction must retain both kinds of data. Our remaining questions concern recognition and extension within a given ambient category.

\begin{problem}
Given fusion and braiding data for $\C$ and a connected \etal\ base $B$, determine all Tannakian subcategories of $\C_B^0$, together with the quotient maps arising from their inclusions.
\end{problem}
The numerical equality \eqref{eq:intro-recognition} tests a candidate algebra. The pointed case is solved by \cref{prop:pointed}, and in general associators and multiplication must also be controlled. The group order and the fusion ring alone are insufficient as \cref{ex:toric} shows.

\begin{problem}
For a given Galois algebra $A$ in $\D$ with group $Q$ and a finite extension $1\to N\to K\to Q\to1$, characterize the $Q$-stable Tannakian subcategories of the neutral component $\D_A^0$ for which the restriction sequence \eqref{eq:stabilizer-exact} is isomorphic to the prescribed extension.
\end{problem}
Stability is the existence criterion for a Galois composite, while \cref{prop:splitting} and \eqref{eq:pair-product} retain the extension class. Thus specifying the abstract kernel and quotient is weaker than specifying the realization diagram.

\begin{problem}
Develop an analogue of the stabilizer and orbit-closure formulas for filtered tensor categories admitting unbounded families of finite Tannakian subcategories, with hypotheses that ensure compatibility of their regular algebra inclusions and automorphism groups.
\end{problem}
The finite-dimensional bounds in \cref{cor:tower-bound} explain the need to enlarge the setting. Such a theory must retain the tensor embeddings and coherent group actions exhibited here. These are the algebraic data governing compatibility at finite stages.

\begin{problem}
Let $B\into A$ be a Galois extension of connected \etal\ algebras in $\C$, with group $G$, and put $\D=\C_B^0$. For a simple object $X\in\D$, consider the free $A$-module $F_A(X)=X\otimes_B A$. Can the monodromy of $X$ with $A$ and the stabilizers of
the simple summands of $F_A(X)$ under the canonical $G$-action on $\D_A$ be used to explore categorical inertia and ramification invariants? Determine their behavior under passage to intermediate bases and seek analogues of the degree and tower formulas of the classical treatment.
\end{problem}

We have already characterized locality of $F_A(X)$ by the monodromy of $X$ with $A$ and established compatibility of local-module constructions with intermediate bases. These results provide a starting point for relating locality to inertia and ramification. A fuller treatment of these invariants and their behavior in towers will appear in forthcoming work.

\section*{AI use disclosure}
The author used ChatGPT (Astra 6.2) to explore proof strategies, review arguments, identify relevant literature, and edit the exposition. The author independently verified all AI generated content and takes full responsibility for the claims made herein.

\end{document}